\documentclass[11pt,letterpaper]{article}

\usepackage[margin=1in]{geometry}
\usepackage{amsmath,amssymb,amsthm,booktabs,microtype}
\usepackage{tikz}
\usepackage[numbers,sort&compress]{natbib}
\usepackage[hidelinks]{hyperref}
\usepackage{bookmark}
\newcommand{\doi}[1]{\href{https://doi.org/#1}{\nolinkurl{#1}}}
\newcommand{\E}{\mathbb E}
\newcommand{\Ber}{\operatorname{Ber}}
\newcommand{\Bin}{\operatorname{Bin}}
\newcommand{\TV}{\operatorname{TV}}
\newcommand{\KL}{\operatorname{KL}}
\newcommand{\ov}{\operatorname{ov}}
\newcommand{\sgn}{\operatorname{sgn}}
\newcommand{\Rfix}{R_{\mathrm{fix}}}
\newcommand{\Rcap}{R_{\mathrm{cap}}}

\newcommand{\Eff}{\mathcal{E}}
\newcommand{\Gplus}{\mathcal{G}_{+}}
\newcommand{\Gall}{\mathcal{G}}
\newcommand{\Mstar}{M_{\ast}}
\newcommand{\Lstar}{L_{\ast}}

\newcommand{\bd}{\overline{\Delta}}
\newtheorem{theorem}{Theorem}
\newtheorem{proposition}{Proposition}
\newtheorem{lemma}{Lemma}
\newtheorem{corollary}{Corollary}
\newenvironment{namedproof}[1]{\begin{proof}[Proof of #1]}{\end{proof}}
\newcommand{\papertitle}{Best-arm identification from pooled counts with imperfect matching}
\newcommand{\paperkeywords}{Best-arm identification, experimental design, aggregate feedback, minimax testing, random allocation}
\newcommand{\paperauthors}{Sehej Jain, Agastya Seth, Yash Tomar}
\author{Sehej Jain\textsuperscript{1}\quad Agastya Seth\textsuperscript{1}\quad
  Yash Tomar\textsuperscript{2}\\[4pt]
  \small\textsuperscript{1}Independent Researcher, San Jose, California, United States\\
  \small\textsuperscript{2}Independent Researcher, Easton, Maryland, United States}
\hypersetup{pdftitle={\papertitle},pdfauthor={\paperauthors},
  pdfsubject={Experimental design with two aggregate counts per pair},
  pdfkeywords={\paperkeywords},pdfdisplaydoctitle=true}
\title{Best-arm identification from pooled counts\\with imperfect matching}
\date{}
\begin{document}
\maketitle

\begin{abstract}
We study how to identify the better of two treatments when outcomes carry no treatment labels. Each pair of cohorts receives complementary treatment quotas and yields two separate success counts. The Bernoulli gap is constant, but the baseline probabilities may differ by a bounded amount fixed before randomization. We show that privately randomizing the size of the quota imbalance can strictly reduce worst-case error. For cohorts of size 32,768, a known gap of $1/32$, a known baseline discrepancy bound of $1/64$ and a minimum treatment share of one quarter, a choice between two splits achieves error below $(0.483)^B/2$ for every pair budget $B$. Every publicly prescribed sequence of imbalance magnitudes has error above $(0.49894)^B/2$, even with adaptive orientations and stopping. Four pairs thus suffice for a three percent error guarantee with private choices, whereas prescribed schedules need at least five. When the largest treatment contrast equals the discrepancy bound and both stay fixed and positive, the optimal one-pair error has order $1/\log n$ as cohort size $n$ grows, compared with order one for any prescribed magnitude. We characterize the optimal error exponent up to constant factors and bound the loss from choosing quotas without knowing the gap.

\medskip
\noindent\textbf{Keywords.} \paperkeywords.

\smallskip
\noindent\textbf{MSC 2020.} 62K05, 62C20, 62L05.
\end{abstract}

\section{Introduction}\label{sec:intro}

Consider a service comparing two interfaces for a comprehension question. A scheduler assigns an interface to each participant. A separate counter receives a cohort identifier and one correctness bit per participant. It has neither an interface tag nor a key for joining outcomes to assignments. The scheduler knows how many participants received each interface, but learns only the total number of correct answers in each cohort. How should it choose the quotas?

A balanced split within every cohort makes the two interfaces indistinguishable. Instead, pair two cohorts, give A more assignments in one and B the same excess in the other, and retain the two counts separately. This keeps the total number of assignments to each interface fixed. Increasing the imbalance increases the signal. It might therefore seem best to use the largest permitted imbalance on every pair.

The difficulty is that the cohorts can have different baseline success probabilities. At the point where the largest signal equals the largest allowed baseline difference, an opposing difference can erase the signal. Reducing the imbalance then makes the expected contrast point in the wrong direction by a predictable amount. This is useful if the designer knows which imbalance was used and the baseline difference was fixed before the choice. A test can reverse a small contrast while trusting a large one.

\paragraph{A finite design decision.}
Suppose each cohort has 32,768 participants and at least a quarter must receive each treatment. Privately choose a 75/25 split with probability $5/6$ and a 62.5/37.5 split otherwise. Toss a fair coin to decide which cohort favors A. For a treatment gap of $1/32$ and baseline difference at most $1/64$, four pairs suffice to guarantee error below $3\%$ with this design. Every schedule that prescribes the split magnitudes publicly in advance needs at least five pairs. Section~\ref{sec:finite} gives the decision rule and a comparison for every positive pair budget. These bounds concern required capacity at fixed cohort size. They do not determine the exact optimal budgets or the average number of pairs used under early stopping.

\paragraph{What sets the value of matching?}
At small signals the relevant tolerance is the sampling noise scale $n^{-1/2}$ for a cohort of size $n$. A private coin determines which cohort favors A, turning the baseline difference into centered noise. Near cancellation, choosing the \emph{size} of the imbalance privately can help too. At fixed positive signal equal to the baseline bound, optimal one-pair error then has order $1/\log n$ instead of order one. Section~\ref{sec:rates} separates these regimes. The asymptotic construction needs very large cohorts. The four-pair conclusion above uses a different argument.

\paragraph{What must the designer know?}
A lower bound on the gap suffices for optimal worst-case orders over larger gaps. Achieving a fixed fraction of the best error exponent at \emph{each} gap is harder. Section~\ref{sec:unknown} gives an obstruction with only two gaps and explains when splitting the budget restores constant efficiency. We also consider uncertainty in the baseline bound, variable cohort sizes and a common rare-outcome scale. All examples are synthetic.

\section{Experiment and risk}\label{sec:model}

There are two arms, A and B. A batch (a \emph{slot}) has $n\ge1$ participants and a center $\mu\in[1/4,3/4]$. Each participant contributes one Bernoulli outcome. The success probabilities on A and B are $\mu+\theta/2$ and $\mu-\theta/2$, respectively, where $\theta=\eta\Delta$ persists across all slots. We seek the sign $\eta\in\{-1,1\}$, with $+1$ denoting A. Initially the gap $0<\Delta\le\bd=1/32$ is known.

Each pair uses two slots of size $n$. Their centers have discrepancy $u=\mu_1-\mu_2$ with $|u|\le\delta$, where $0\le\delta\le1/2$ is known. The entire sequence of centers is fixed by slot before any private draws or observations. Across pairs the centers can be unrelated. Within each pair the learner commits to an orientation $s\in\{-1,1\}$ and a magnitude $d$ before seeing either total. The first slot assigns $(n+sd)/2$ participants to A and the rest to B. The second reverses the quotas. A feasible magnitude is an integer $0\le d\le n$ of the same parity as $n$. The cap $r>0$ is itself feasible.

Conditional on the history, centers and current action, outcomes are fresh independent bits. The learner receives the two totals $Y_1,Y_2$ separately and remembers its action. It can use past observations and private randomness to choose later actions and stop early. The budget is an integer $B\ge1$ limiting the number of pairs on every path. The error probability averages over outcomes and policy randomization. Write $R_\pi$ for the largest error probability of policy $\pi$ over both signs and all admissible fixed center sequences.

Let $\Rfix$ and $\Rcap$ be the infima of this risk with $d=r$ throughout and with any feasible $d\le r$, respectively. Both allow private orientations. A \emph{prescribed schedule} specifies all magnitudes publicly in advance, possibly different across pairs. Its orientations may still be private and adaptive. Thus a secretly drawn schedule belongs to the capped class even when drawn before the first pair.

Write $m=\Delta d/n$, $a=\Delta r/n$, $\sigma=n^{-1/2}$ and $Z=s(Y_1-Y_2)/n$. At fixed centers and action,
\begin{equation}\label{eq:contrast}
 \E Z=\eta m+s u,\qquad
 \E\exp\{t(Z-\E Z)\}\le\exp(t^2\sigma^2/4).
\end{equation}
The bound follows from Hoeffding's lemma for $2n$ independent terms of width $1/n$. Ordinary sign decisions use fair ties.

\paragraph{Information available when choosing the centers.}
The prescribed magnitudes are known when the centers are fixed. A magnitude selected from previous observations is outside that benchmark, as is a secret schedule. In both classes the policy itself is known. Keeping a draw private means only that the centers cannot depend on its realization. It gives no privacy guarantee to participants. The learner knows its own draw when making the final decision.

With $p_A=\mu+\theta/2$, $p_B=\mu-\theta/2$ and $A_1=(n+sd)/2$, the first count has law
\[
   \Bin(A_1,p_A)*\Bin(n-A_1,p_B)
\]
at $\mu=\mu_1$, where $*$ denotes convolution. The second uses $\mu_2$ and $n-A_1$ assignments to A. If the counts were merged, equal centers within each pair would make the combined law invariant to swapping the signs for every action. Conversely, a counter that retains arm totals gives a more informative experiment (Appendix~\ref{app:bench}).

The example assumes cohorts formed before assignment, a stable additive treatment gap and no interference. For example, routing might divide a common queue under fixed eligibility and time filters. A system that can link outcomes back to assignments need not discard those labels. Historical comparisons can reveal implausible matching assumptions, but cannot certify a bound on future counterfactual baselines.

\section{A finite gain from two magnitudes}\label{sec:finite}

Call $a=\delta>0$ \emph{cancellation}. In the adverse orientation at $|u|=\delta$, the largest permitted imbalance gives zero expected contrast. Half that imbalance gives a signed mean of $-\delta/2$. The challenge is to handle \emph{every} discrepancy between zero and the bound with a single rule.

\begin{proposition}[Two magnitudes]\label{prop:finite}
Let $a=\delta>0$, $n$ be even and $r$ divisible by four. Suppose $N=n\delta^2\ge4$. Every prescribed schedule has risk strictly above $(0.49894)^B/2$. Private designs using only $r$ and $r/2$ have the following guarantees.
\begin{enumerate}
\item For $N\ge8$ the risk is below $(0.483)^B/2$ for every $B$. For $N\ge400$ a simpler design gives at most $(0.48)^B/2$.
\item With one pair and $r=n$, the risk is below $0.24942$ throughout $N\ge4$. A separate, elementary bound useful for $N\ge5$ is
\begin{equation}\label{eq:finite}
 \frac{1+\exp(-N)+\max\{1/N,\exp(-(N-1)/2)\}}{5}.
\end{equation}
For $r<n$ and $N\ge8$, adding $0.0017$ to \eqref{eq:finite} gives a bound below $0.227$.
\item With two pairs, $n=r=8192$ and $\Delta=\delta=1/32$, a threshold rule gives risk below $0.1168$.
\end{enumerate}
\end{proposition}

For the mixed allocation in the introduction, take $r=n/2$, $\Delta=1/32$ and $\delta=1/64$. Then $N=8$, just as for $n=r=8192$ and $\Delta=\delta=1/32$. At either design and $B=2$, part 1 gives risk below $0.116645$ versus above $0.12447$ for every prescribed schedule. The ratio of the two bounds is $(0.483/0.49894)^B$, about $0.968$ at one pair and below $1/2$ at 22 pairs. This compares an upper bound with a lower bound. It does not estimate either procedure's actual error.

At four pairs the $3\%$ target lies between the two bounds.
\[
 \tfrac12(0.483)^4<0.02722<0.03<0.03098<\tfrac12(0.49894)^4 .
\]
In the mixed example, private choice thus saves at least one pair in required worst-case capacity, or two reports and 65,536 participants.

\subsection{Why a prescribed schedule loses}\label{sec:public}

At each prescribed magnitude $d$, draw $U=\pm m$ with equal probabilities and set the centers to $1/2+U/2,1/2-U/2$. The prior is admissible because $m\le\delta$. Whatever the orientation, the component $U=-sm$ under sign $+1$ and the component $U=sm$ under sign $-1$ give the same expected count in each slot. This matches half the prior mass. For $d=n$ the two matched laws coincide exactly. At mixed allocations, equal means alone are insufficient.

Write $\ov(P,Q)=\sum_y\min\{P(y),Q(y)\}=1-\TV(P,Q)$. In the matched components all individual probabilities lie in $[15/32,17/32]$. Replacing a count by a binomial of the same mean costs at most
\[
 \epsilon=\frac{n\Delta^2}{2(15/16)(n-1)}
\]
in total variation. The estimate uses the two distinct Bernoulli probabilities in the count and a second difference of the law with two bits removed (Appendices~\ref{app:bin} and~\ref{app:tighter}). Four replacements and the half weight give overlap at least $1/2-2\epsilon>0.49894$, since $N\ge4$ implies $n\ge4096$.

Draw the discrepancies independently for the scheduled magnitudes. Conditional on a common private random tape and any past observations, the next pair has the same overlap bound. The minimum of the two path probabilities dominates the product of the conditional minima. Summing from the leaves, with unit overlap at unused steps after stopping, gives transcript overlap greater than $(0.49894)^B$. Half the overlap is the optimal error under equally likely signs. The prior average lower bounds worst-case error.

\subsection{A decision for every budget}\label{sec:product}

A sequence of hard decisions can hide differences in reliability. Instead, assign a positive cost to each sign on each pair. Let $\omega=d/r$ be $1$ with probability $5/6$ and $1/2$ otherwise. Choose the orientation fairly and independently. Use fresh, independent choices across pairs. Write $z=Z/\delta$. The degree-twelve polynomials $C_\omega$ in Appendix~\ref{app:polynomial} satisfy
\begin{equation}\label{eq:cost}
 C_\omega(z)C_\omega(-z)\ge1\quad(z\in\mathbb R),\qquad
 \E C_\omega(\eta Z/\delta)<0.483\quad(N\ge8).
\end{equation}
The expectation includes both design choices and the two counts, at every admissible pair of centers. Put $\Pi_e=\prod_{i=1}^B C_{\omega_i}(eZ_i/\delta)$ for $e=\pm1$. Recommend A with probability
\[
 \frac{\Pi_{-1}}{\Pi_{+1}+\Pi_{-1}}.
\]
The product constraint gives $\Pi_{+1}+\Pi_{-1}\ge2$. Conditional error is therefore at most $\Pi_\eta/2$. Taking expectations at fixed centers proves the first bound of part 1 by independence. The final recommendation is randomized even after the totals have been observed.

The search for the coefficients used a normal approximation. The guarantee uses the Bernoulli laws. A polynomial needs only finitely many moments. In signed units, the noise variance is $V-\omega x/n$, where $x=\eta s u/\delta$ and $V\le1/16$ is common to the four actions. Replacing the noise moments through degree twelve by normal moments at variance $V$ costs less than $0.000937$ in the average. The resulting polynomial in discrepancy and variance solves the heat equation. A boundary calculation gives the bound $0.48197$. Appendix~\ref{app:polynomial} verifies these inequalities and positivity on the whole line using rational arithmetic. The simpler decision in Appendix~\ref{app:every} has a larger size requirement and gives no such guarantee at $N=8$.

\subsection{Reading an adverse pair}\label{sec:example}

Suppose A is better, $s=+1$, and $(\mu_1,\mu_2)=(63/128,65/128)$ in the mixed example. Table~\ref{tab:example} evaluates the one-pair recommendation at two possible observations. In each row the counts happen to equal their conditional means.

\begin{table}[htbp]
\centering
\caption{Two observations at discrepancy $-1/64$. Each row assigns 32,768 participants to A across the pair. The last column gives a conditional action probability.}
\label{tab:example}
\begin{tabular}{@{}lrrrc@{}}
\toprule
$d/r$ & A quotas & $(Y_1,Y_2)$ & $Z/\delta$ & $\Pr(\text{recommend A})$\\
\midrule
$1$ & $(24576,8192)$ & $(16384,16384)$ & $0$ & $0.5000$\\
$1/2$ & $(20480,12288)$ & $(16256,16512)$ & $-1/2$ & $0.8526$\\
\bottomrule
\end{tabular}
\end{table}

The full-cap tie gives equal costs. At half cap the difference is $-256$, giving costs $0.41815$ and $2.41963$ for A and B. The rule therefore favors A with probability $241963/283778$ despite the negative contrast. For several pairs, multiply the costs for each sign before normalizing.

\subsection{Alternatives for one and two pairs}\label{sec:single}

Choose a fair orientation independently. With probability $4/5$ take $d=r$ and use the sign of $Z$. Otherwise take $d=r/2$. Let $\ell_\pm$ be the distances from $Z/\delta$ to
\[
 S_+=\{-1/2,3/2\},\qquad S_-=-S_+.
\]
These sets give the possible means at the two endpoint discrepancies. Recommend A with probability $\ell_-^2/(\ell_+^2+\ell_-^2)$. The denominator is at least $1/2$ by separation.

\begin{namedproof}{the elementary bound \eqref{eq:finite} at $r=n$}
Put $b=1-|u|/\delta$ and $x=Nb^2$. At half cap the conditional mean of $Z/\delta$ is within $b$ of $S_\eta$ and the variance is at most $1/(2N)$. Using the point closest to the mean gives error at most $\min\{1,(2x+1)/N\}$.

At $d=r=n$, $n\eta Z$ is a difference of independent binomials with probabilities $p\ge p'$ in signed order. The sign rule is likelihood-optimal against the swapped law. Its conditional error is half the overlap by symmetry, hence at most
\begin{align*}
 &\tfrac12(\sqrt{pp'}+\sqrt{(1-p)(1-p')})^{2n}\\
 &\qquad\le\tfrac12 e^{-n(p-p')^2}
\end{align*}
by affinity and Cauchy--Schwarz. The two orientations give differences $\delta b$ and $\delta(2-b)$. The mixture has error at most
\[
 \tfrac15\big[e^{-x}+e^{-N}+\min\{1,(2x+1)/N\}\big].
\]
This is convex up to $x=(N-1)/2$ and decreasing thereafter. Evaluating at zero and the kink gives~\eqref{eq:finite}.
\end{namedproof}

At $N=8$, \eqref{eq:finite} is below $0.225068$. At $N=4$ it exceeds $1/4$, so the improvement there uses a fourth-moment refinement (Appendix~\ref{app:four}). Appendix~\ref{app:tighter} gives the mixed case. For two pairs at $n=r=8192$, a simpler alternative to the polynomial rule uses full imbalance first. It reports the sign of $Z$ if $|Y_1-Y_2|>160$ and defers to a fresh one-pair decision otherwise, including at equality (Appendix~\ref{app:two}).

The strict comparison for $N\ge8$ persists in a neighborhood of the nominal gap and tolerance for fixed $n,r$, uniformly over budgets. The continuity proof gives no usable numerical radius. In particular, knowing only a lower bound on the gap does not establish the polynomial guarantee for every larger gap (Appendix~\ref{app:sensitivity}).
\section{Optimal rates and the matching tolerance}\label{sec:rates}

For fixed slot size, we now compare a design that always uses the maximum imbalance with one allowed to choose any feasible magnitude up to that cap. The results hold throughout $0<\Delta\le1/32$ and $0\le\delta\le1/2$ unless a narrower range is specified. Write $x_+=\max\{x,0\}$ and put
\begin{align}
 q&=\frac{a^2}{\sigma^2+\delta^2},\qquad v=n(a-\delta)_+^2,\nonumber\\
 \lambda&=\sigma+(\delta-a)_+,\qquad
 M=1+\lfloor\log_2\max\{1,\delta/\lambda\}\rfloor .
 \label{eq:scales}
\end{align}
Other logarithms are natural. The constants in $\asymp$ are universal.

\begin{theorem}[Optimal orders]\label{thm:full}
At fixed slot size $n$,
\begin{align}
 -\log\Rfix &\asymp 1+B(q+v),\nonumber\\
 -\log\Rcap &\asymp 1+B(q+v+\log M).
 \label{eq:orders}
\end{align}
For $B=1$ and $v\le1$, $\Rcap\asymp1/M$ while the risk at any prescribed feasible magnitude up to $r$ is bounded below by a positive universal constant.
\end{theorem}

The three terms in the rate have different origins. A fair orientation turns the baseline discrepancy into noise in $q$. A positive margin $a-\delta$ survives even the least favorable orientation and gives $v$. Privately choosing a distance from cancellation contributes $\log M$. The additive one accounts for guessing. Table~\ref{tab:rates} gives four consequences.

\begin{table}[htbp]
\centering
\caption{Orders of negative log minimax error, with $\psi=1+Bq$. Both designs allow private orientations.}
\label{tab:rates}
\begin{tabular}{@{}lll@{}}
\toprule
Regime & Fixed $r$ & Cap $r$\\
\midrule
$a\le\sigma/16$ & $\psi$ & $\psi$\\
$\delta\ge2a$ & $\psi$ & $\psi$\\
$\delta=a\gg\sigma$ & $1+B$ & $1+B(1+\log M)$\\
$\delta\le a/2$ & $1+Bna^2$ & $1+Bna^2$\\
\bottomrule
\end{tabular}
\end{table}

At fixed $a=\delta>0$ along feasible designs, $M\asymp\log n$ as $n$ grows. Hence the one-pair risk under the cap has order $1/\log n$. At $\delta=a/2$ and fixed $a>0$, $v$ diverges with $n$ while $q$ remains bounded. A formula based only on $q$ would fail there even with the prescribed magnitude $r$.

\begin{theorem}[Weak signals]\label{thm:weak}
If $\Delta r\le\sqrt n/16$, then
\begin{equation}\label{eq:weak}
 \tfrac14 e^{-240Bq}\le\Rcap\le\Rfix
 \le\min\{\tfrac12,\exp[-Ba^2/(\sigma^2+2\delta^2)]\}.
\end{equation}
More generally allow adaptive sizes $n_i$ and magnitudes $d_i$ within a deterministic finite horizon, with $\Delta d_i\le\sqrt{n_i}/16$. If
\begin{equation}\label{eq:path}
 q_i=\frac{\Delta^2d_i^2}{n_i+n_i^2\delta^2},\qquad
 \sum_i q_i\le Q
\end{equation}
on every path, the risk is at least $\tfrac14 e^{-240Q}$. For prescribed sizes and magnitudes, independent fair orientations permit risk at most $\min\{1/2,\exp(-\sum_i q_i/2)\}$.
\end{theorem}

For error $\alpha\le1/8$ in the weak regime, the number of pairs has order $\log(1/\alpha)/q$, rounded up. Relative to exact matching, the cost factor in this rate is $1+n\delta^2$. At $n=10{,}000$, it is two for a one-percentage-point tolerance and 26 for five points. These factors compare rate expressions, not exact sample sizes. Each pair costs two reports and $2n$ participants.

\paragraph{Guide to the proofs.}
Section~\ref{sec:upper} gives the sign and reversal tests. Section~\ref{sec:weakproof} bounds the information in both counts and composes it over a stopped history. The selector construction there gives a lower bound with constant $2048$. The derivative estimate of Appendix~\ref{app:rare} at $\varepsilon=1$ gives the stated $240$ with the same prior. Section~\ref{sec:strong} supplies the remaining converse for Theorem~\ref{thm:full} and relates one-pair error to the number of available magnitudes. Section~\ref{sec:unknown} proves the adaptation result.

\section{Choosing the imbalance}\label{sec:upper}

\paragraph{The ordinary sign test.}
With a fresh fair orientation, $\cosh(tu)\le e^{t^2\delta^2/2}$ adds at most $\delta^2$ to the variance proxy in \eqref{eq:contrast}. For prescribed sizes and magnitudes write $m_i=\Delta d_i/n_i$ and $\sigma_i^2=1/n_i$. Weight $Z_i$ by $m_i/(\sigma_i^2/2+\delta^2)$ and take the sign of the sum. The signed mean and variance proxy of the weighted sum both equal $\sum_i m_i^2/(\sigma_i^2/2+\delta^2)$. Chernoff's bound gives the exponential upper bounds in Theorem~\ref{thm:weak}.

For fixed orientations, permute bits within each slot under the two signs to align $n-d$ common probabilities. Couple the remaining bits by common uniforms. Their contributions to $Z$ under plus dominate those under minus pointwise. After averaging over orientations, the weighted sums under the two signs are reflections, since flipping every orientation exchanges the two count laws. Dominance and fair ties thus give error at most $1/2$, even for zero weights. If zero imbalance is the only action, the laws coincide and minimax risk is $1/2$. At $d=r$ and $a>\delta$ each signed mean is at least $a-\delta$ even conditional on the orientation, giving risk at most $e^{-Bv}$ for the sign of the sum.

\subsection{Choosing a distance from cancellation}\label{sec:scales}

Put $T_0=\delta/\lambda$. For $T_0\ge64$ form the targets
\[
 H_j=\frac{\delta}{8\cdot16^j}\ \ge\sqrt{\delta\lambda},
 \qquad j=0,1,\ldots .
\]
There are $J=1+\lfloor(\log_2 T_0-6)/8\rfloor$ targets, and none below $64$. The second requires $T_0\ge2^{14}$. At $a=\delta=1/32$ this means $n\ge2^{38}$ per slot. The third needs $n\ge2^{54}$. At $n=10^6$ the scale count is $M=5$ and there are no such targets. This construction explains the asymptotic gain, whereas Proposition~\ref{prop:finite} already separates the designs at $n=8192$.

Round each $\delta-H_j$ down to a feasible $m_j=\Delta d_j/n$ under the cap. Indeed $H_j\ge(\delta-a)_+$, the target signal is at least $7\delta/8$ and the first positive grid point and step are at most $2\Delta/n\le\sigma/16$. Hence
\[
 h_j=\delta-m_j\in[H_j,17H_j/16].
\]
These distances are at most $\delta/6$, and successive distances differ by a factor greater than six.

\begin{figure}[htbp]
\centering
\begin{tikzpicture}[x=1.72cm,y=0.68cm,font=\small,>=stealth]
\definecolor{aInk}{RGB}{10,87,105}
\definecolor{bInk}{RGB}{136,64,30}
\foreach \x/\labeltext in {-1.5/{-3/2},0/{0},1.5/{3/2}} {
  \draw[black!40,densely dotted] (\x,-.28) -- (\x,2.63);
  \draw (\x,-.1) -- (\x,.1);
  \node[below=1.2pt] at (\x,0) {$\labeltext$};
}
\draw[<->] (-3.07,0) -- (3.07,0) node[right] {$Z/h$};
\node[anchor=east,text=aInk] at (-3.1,2.28) {Choose A};
\node[anchor=east,text=bInk] at (-3.1,.99) {Choose B};
\draw[aInk,line width=1.5pt] (-1.5,2.28) -- (0,2.28);
\draw[aInk,->,line width=1.5pt] (1.5,2.28) -- (3.05,2.28);
\draw[bInk,<-,line width=1.5pt] (-3.05,.99) -- (-1.5,.99);
\draw[bInk,line width=1.5pt] (0,.99) -- (1.5,.99);
\fill[aInk] (-1.5,2.28) circle (2.25pt);
\fill[bInk] (1.5,.99) circle (2.25pt);
\foreach \x in {0,1.5} \draw[aInk,fill=white,thick] (\x,2.28) circle (2.25pt);
\foreach \x in {-1.5,0} \draw[bInk,fill=white,thick] (\x,.99) circle (2.25pt);
\draw[black,line width=1.8pt] (-1.25,3.12) -- (-.25,3.12);
\draw[black,line width=1.8pt,->] (1.75,3.12) -- (3.05,3.12);
\node[above] at (-.75,3.12) {$k\le h/2$};
\node[above] at (2.35,3.12) {$k\ge3h$};
\node[anchor=east] at (-3.1,3.12) {Adverse case};
\end{tikzpicture}
\caption{The reversal rule at one scale. Filled endpoints are included. At zero the test tosses a fair coin. When A is better but the orientation is adverse, the top segments bound $Z/h$ for perturbations of at most $h/4$. Both lead to A. OpenAI GPT-6.3 Astra helped write the TikZ code for this diagram.}
\label{fig:rule}
\end{figure}
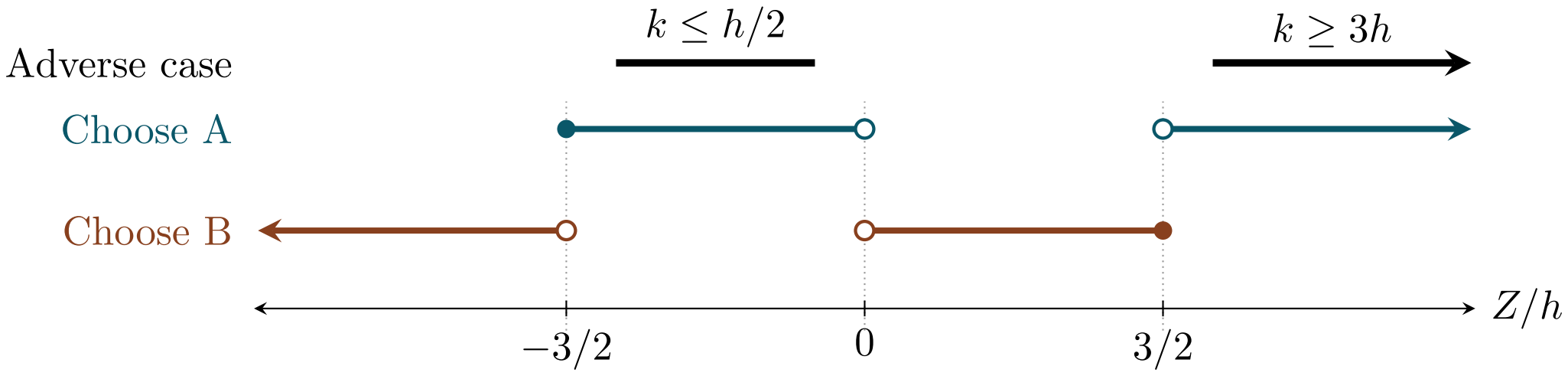

Choose one target uniformly and privately. Even a fixed orientation works. With $h=h_j$ decide
\begin{equation}\label{eq:rule}
 \widehat\eta=
 \begin{cases}
 \sgn Z & |Z|>3h/2,\\
 -\sgn Z & 0<|Z|\le3h/2,\\
 \text{a fair sign} & Z=0 .
 \end{cases}
\end{equation}
Write $k=\delta-|u|$. The conditional mean of $\eta Z$ is either $2\delta-h-k$ or $k-h$. The first is at least $\delta-h$. In the second case, $k\le h/2$ puts the mean in $[-h,-h/2]$, while $k\ge3h$ puts it at or above $2h$. A perturbation of size at most $h/4$ leaves these decisions correct (Figure~\ref{fig:rule}). The exceptional intervals $(h_j/2,3h_j)$ are disjoint. Any fixed $k$ can spoil at most one target.

Thus one pair has error at most
\[
 1/J+2e^{-n\delta\lambda/16}
\]
when $J\ge1$, since $nh^2\ge n\delta\lambda\ge T_0$. A fair orientation halves the first term because only the adverse orientation can fail on the small-noise event. Two targets alone do not put the fixed-orientation bound below $1/2$.

For $M\ge64$, $J\ge(M-6)/8\ge M/9$ and $2e^{-T_0/16}\le32/T_0\le1/M$. A majority over $B$ independent draws therefore errs with probability at most $2^B(10/M)^{B/2}$ by a union bound over subsets. This gives exponent at least $(B/2)\log(M/40)\ge(B/20)\log M$. For $2\le M<64$, $\delta\ge2\lambda$ implies $a\ge\delta/2$ and $q\ge1/5$, so the ordinary sign suffices up to constants.

\paragraph{What must stay hidden.}
At $d=n$ and $\delta\ge\Delta$, an orientation known before the centers are chosen can be canceled by setting $\mu_1=1/2-s\theta/2$ and $\mu_2=1/2+s\theta/2$. Every bit is fair. Reversal instead needs the magnitude hidden from the choice of centers. If the discrepancy bound is understated, every scale can fail in the adverse orientation (Appendix~\ref{app:sensitivity}). Without a credible bound, the fair-orientation sign test at $r$ needs neither the gap nor the tolerance and retains the guessing guarantee.
\section{A single prior for weak signals}\label{sec:weakproof}

For discrete laws define affinity and overlap by
\begin{align*}
 \rho(P,Q)&=\sum_y\sqrt{P(y)Q(y)},\\
 \ov(P,Q)&=\sum_y\min\{P(y),Q(y)\}=1-\TV(P,Q).
\end{align*} With equal sign probabilities the optimal error is $\ov/2\ge\rho^2/4$ by Cauchy--Schwarz. A prior supported on allowed fixed sequences lower bounds worst-case risk. Draw independently in \emph{each slot}
\[
 X\sim\mathrm{Beta}(3,3),\qquad \mu=\tfrac12+\delta(X-\tfrac12).
\]
The interval of support has width $\delta$, so even independent draws obey the pair constraint. Let $P_\pm$ be the resulting laws of one pooled count at the two signs and a common action, with $d$ now denoting its absolute imbalance.

\begin{lemma}[Two smoothing bounds]\label{lem:weak}
For any feasible action put $\Xi=\Delta^2d^2$. Then
\begin{align*}
 1-\rho(P_+,P_-) &\le \min\left\{\frac{64\Xi}{n},
 \frac{128\Xi}{(n+1)(n+2)\delta^2}\right\}\\
 &\le\frac{256\Xi}{n+n^2\delta^2}.
\end{align*}
Omit the second entry when $\delta=0$.
\end{lemma}

\begin{proof}
Permute the participants separately under the two signs to align $n-d$ equal-probability bits. The remaining $d$ bits all change in the same direction. The pooled count is invariant to this operation. Revealing additional variables can only decrease affinity by Cauchy--Schwarz. When those variables have a common law, the augmented affinity averages conditional affinities.

\paragraph{Independent smoothing.}
First reveal the center. For $d>0$ divide the common bits as evenly as possible among $d$ groups, each with one changing bit, and reveal the group totals. In a group of $\ell$ common bits, represent each as fair with probability $1/4$ and as a residual Bernoulli otherwise. This is possible since all probabilities lie in $[1/8,7/8]$. Reveal the selectors and residual outcomes, leaving $K_0\sim\Bin(\ell,1/4)$ fair bits before conditioning. Relative to $R=\Bin(K_0+1,1/2)$, the conditional remaining sum $\Bin(K_0,1/2)+\Ber(p)$ has density $1+(2p-1)z_x$ where $z_x=2x/(K_0+1)-1$. It is at least $1/4$ and $\E_R z_x^2=1/(K_0+1)$. The densities differ by $\pm2\Delta z_x$, so KL is at most the chi-squared divergence, at most $16\Delta^2/(K_0+1)$. Since $\E[1/(K_0+1)]\le4/(\ell+1)$ by integrating the generating function, and $\ell+1\ge\lfloor n/d\rfloor\ge n/(2d)$, summing group divergences gives at most $128\Delta^2d^2/n$. Data processing and $1-\rho\le\KL/2$ (Jensen) prove the first entry. At $d=0$ the loss vanishes.

\paragraph{Shared smoothing.}
Now keep $X$ hidden. Independently for each participant select a baseline bit of parameter $X$ with probability $\delta$, and otherwise a signal bit of parameter
\[
 \tfrac12\ \pm\ \frac{\theta}{2(1-\delta)}
\]
according to the arm. The conditional marginal is exactly $\mu\pm\theta/2$, and the bits are independent given $X$. Reveal the aligned selectors and the outcomes of selected signal bits in the $n-d$ common positions. These disclosures have a common law independent of $X$. Subtracting disclosed successes leaves the convolution
\[
 b_{K_1} * \Bin(j,p),\quad
 p\in\left\{\tfrac12-\frac{\Delta}{2(1-\delta)},\
             \tfrac12+\frac{\Delta}{2(1-\delta)}\right\}.
\]
Here $K_1\sim\Bin(n,\delta)$ marginally, $j\le d$ counts the undisclosed signal bits, and $b_{K_1}$ is the beta-binomial law of the $K_1$ bits sharing $X$. No independence between $j$ and $K_1$ is needed.

The key gain comes from a discrete derivative on a scale of $K_1$ instead of $\sqrt{K_1}$. With zero extension and $c_k=30/\prod_{i=1}^5(k+i)$, beta integration gives
\begin{align*}
  b_k(x)&=c_k(x+1)(x+2)(k-x+1)(k-x+2)
\end{align*}
for $0\le x\le k$. Its square roots satisfy
\begin{align*}
 G_k&=\sum_x(\sqrt{b_k(x)}-\sqrt{b_k(x-1)})^2\\
 &\le 16/(k+1)^2.
\end{align*}
Appendix~\ref{app:variation} proves the inequality including the endpoints. For one signal bit and $p\in[1/4,3/4]$, the Fisher information is bounded by
\[
 I_1(p)\le 4\sum_x\frac{(b_k(x-1)-b_k(x))^2}{b_k(x-1)+b_k(x)}\le8G_k ,
\]
omitting zero denominators. For $j\ge1$, differentiate one coordinate and multiply by $j$ by symmetry. At the evaluation point, convolution with the other $j-1$ bits is a fixed kernel for the single-coordinate derivative. Its output score is the conditional expectation of the input score, so Jensen gives $I_j(p)\le j^2 I_1(p)$. The vector of square roots of the probabilities has speed $\sqrt{I_j(p)}/2$. The loss is half the squared chord length, hence at most $j^2G_k$ times the squared parameter difference. That difference in absolute value is $\Delta/(1-\delta)\le2\Delta$. The loss is thus at most $64\Delta^2d^2/(K_1+1)^2$, also valid for $j=0$.

For $\delta>0$ we have
\begin{align*}
 \E[(K_1+1)^{-2}]&\le 2\int_0^1(1-z)(1-\delta+\delta z)^n\,dz\\
 &\le \frac{2}{\delta^2(n+1)(n+2)} .
\end{align*}
The first step uses $(k+1)^{-2}\le2/[(k+1)(k+2)]$. The second substitutes $w=1-\delta+\delta z$ and extends the integral down to zero. This proves the second entry. Splitting at $n\delta^2=1$ proves the last inequality.
\end{proof}

\subsection{Adaptive histories}\label{sec:paths}

\begin{namedproof}{Theorem~\ref{thm:weak}}
Section~\ref{sec:upper} gives the sign test, including the fair-tie guarantee. For the converse include the independent random tape in the transcript and pad unused decisions after stopping with deterministic feedback of zero cost. Conditional on the tape the policy is deterministic. At a history $\xi$ let $p_\xi,q_\xi$ be the two next observation laws and $\rho_\xi$ their affinity. Unused prior draws are independent of the history. For a pair the conditional laws factor over its slots, so its affinity is the product of the slot affinities. Factoring the two path probabilities gives
\[
 \rho(P_{\mathrm{tr}},Q_{\mathrm{tr}})=\E_g\prod_\xi\rho_\xi,\quad
 g_\xi(y)=\sqrt{p_\xi(y)q_\xi(y)}/\rho_\xi .
\]
The product follows the sampled path and the expectation also averages the common tape. All affinities are positive. The kernel uses only paths possible under both hypotheses, so the pathwise cap still holds. A cap in expectation under the original laws alone would not justify this step.

If each slot has loss at most $C q_i$ and at most $1/2$, then $1-x\ge e^{-2x}$ for $0\le x\le1/2$ gives slot affinity at least $e^{-2Cq_i}$. Counting two slots per pair gives transcript affinity at least $e^{-4CQ}$. Squaring in the testing inequality gives risk at least $\tfrac14e^{-8CQ}$.

The two selectors in Lemma~\ref{lem:weak} give $C=256$ and loss at most $64/256=1/4$ under the weak-signal restriction, hence the exponent constant $2048$. The same conclusion holds whenever every $q_i\le1/512$, even without the restriction.

For the stated constant, specialize the single-slot derivative calculation of Appendix~\ref{app:rare} to $\varepsilon=1$. The center prior is then exactly the one above. With $\Xi_i=\Delta^2 d_i^2$ the estimate gives
\[
 1-\rho_i^{\rm slot}\le
 \min\{15\Xi_i/n_i,\ 8\Xi_i/(n_i^2\delta^2)\}\le30q_i ,
\]
omitting the second entry at $\delta=0$. The first entry is at most $15/256$ under the restriction. Thus $C=30$ gives $8C=240$. For fixed size and cap take $Q=Bq$. The single-slot estimate uses only the convolution and prior, independently of this path argument.
\end{namedproof}
\section{Why randomizing the magnitude helps}\label{sec:strong}

Near cancellation we couple the slot centers as $1/2+U/2,1/2-U/2$ for $|U|\le\delta$. Write $P_{\eta,U}$ for the conditional pair law at a given action $(s,d)$.

\begin{lemma}[Overlap under a change of centers]\label{lem:overlap}
For $m=\Delta d/n$ let $z=|s m+(U-U')/2|$, the absolute difference of expected fractions in either slot under $(+,U)$ and $(-,U')$. Then
\[
 \ov(P_{+,U},P_{-,U'})\ge \tfrac14 \exp(-32 n z^2).
\]
\end{lemma}

\begin{proof}
Translate every individual success probability under the plus law by the same amount within each slot, of magnitude $z$, so the expected counts agree with the minus law. Call the translated count law $P'$. Its probabilities for individual participants belong to $[1/8,7/8]$, since the new mean fraction lies in $[1/4-\Delta/2,3/4+\Delta/2]$ and within-slot probabilities have spread at most $\Delta$. A sum of $n$ such bits is within $8\Delta^2$ in TV of the binomial with the same mean (Appendix~\ref{app:bin}). By the triangle inequality and the product bound on TV, $\TV(P',P_{-,U'})\le32\Delta^2\le1/32$.

Write $P=P_{+,U}$, $Q=P_{-,U'}$. By independence before pooling and conditional Jensen after pooling,
\[
 \E_P[(dP'/dP)^2]\le(1+16 z^2)^{2n}\le e^{32nz^2}.
\]
Indeed the one-bit second moment is $1+z^2/[p(1-p)]$ for original probability $p$. For the region $\mathcal A$ where a test declares minus, if $Q(\mathcal A^c)\ge1/4$ the sum of errors already suffices. Otherwise $P'(\mathcal A)\ge1/2$ and Cauchy--Schwarz gives $P(\mathcal A)\ge e^{-32nz^2}/4$. Minimize the sum of errors over $\mathcal A$.
\end{proof}

\begin{namedproof}{Theorem~\ref{thm:full}}
Section~\ref{sec:upper} gives exponents at least $\log2$, $Bq/2$ and $Bv$ by using the best sign guarantee. Under the cap, Section~\ref{sec:scales} adds a constant multiple of $B\log M$ when $M\ge64$. The maximum bounds the sum up to constants. For one pair use $10/M$ above that cutoff and guessing below it. We prove the converse in three steps.

\paragraph{Prescribed magnitude.}
For $m=a$ put equal masses at $U=\pm\min(a,\delta)$. Pair the mass at $U=-s\min(a,\delta)$ under plus with that at its negative under minus. Lemma~\ref{lem:overlap} gives mixture overlap at least $e^{-32v}/8$ independently of the orientation. For any prescribed $m\le\delta$ use $\pm m$, giving $z=0$ and TV at most $32\Delta^2$. Including the half weight and equal sign probabilities gives risk at least $(1-32\Delta^2)/4\ge31/128$. Appendix~\ref{app:tighter} refines this bound and treats different publicly prescribed magnitudes.

\paragraph{A prior for all magnitudes simultaneously.}
When $\delta>0$, put probability $1/4$ at each endpoint $\pm\delta$ and distribute the remaining half with conditional density
\[
 f(u)=\frac{1}{2\log(1+\delta/\lambda)}\frac{1}{\lambda+\delta-|u|},
 \qquad |u|\le\delta .
\]
For any $0\le m\le a$ write $h=\delta-m$. If $h\ge\lambda/2$, use plus centers indexed by $U=-s m+x$ and minus centers indexed by $U'=s m+x$ for $|x|\le h/2$. Both lie in the support, $z=0$, and both densities are at least $1/[2\log(1+\delta/\lambda)(\lambda+3h/2)]$. Integrating their pointwise minimum over this interval gives common mixing mass at least $c/M$ including the half weight. Indeed $\lambda\le2h$ and $\log(1+\delta/\lambda)\le (M+1)\log 2$. Pairing these submeasures is valid since the minimum of two integrals dominates the integral of the minima.

If $h<\lambda/2$, match the opposing endpoint atoms with $U=-s\delta$. Now $z=|m-\delta|$. When $h\ge0$ we have $(\delta-a)_+\le h$ and hence $h<\sigma$. When $h<0$, $-h\le(a-\delta)_+$. Thus $nz^2\le 1+v$. At $\delta=0$ simply take $U=0$. In all cases the pair overlap is at least $c e^{-32v}/M$ for a universal $c>0$. The choice of matched portions may depend on the action, but the prior itself is fixed before the action.

\paragraph{Composition.}
Draw $U$ independently by pair. At every history, pair overlap is at least $\beta=c e^{-32v}/M$ for the cap, or $\beta=e^{-32v}/8$ for prescribed magnitude. To see that transcript overlap is at least $\beta^B$, bound the minimum of the path probabilities below by the product of conditional minima. Sum from the leaves and average over the tape, assigning overlap one to padded steps. This gives risk at least $\beta^B/2$. When $q>1/512$ the constant per-pair cost is absorbed into a universal multiple of $q$. When $q\le1/512$ use Section~\ref{sec:paths} instead. The same overlap argument at $B=1$ and $v\le1$ gives lower bounds of order $1/M$ under the cap and a constant for every prescribed magnitude, regardless of $q$. This proves both comparisons.
\end{namedproof}

\begin{corollary}[How many magnitudes?]\label{cor:support}
For one pair with $v\le1$, restrict the learner to a distribution supported on at most $S_0\ge1$ feasible magnitudes of its choice. The minimax risk is of order $1/\min\{S_0,M\}$. A public orientation suffices for this order.
\end{corollary}
\begin{proof}
A guess may take a pair and ignore it. Target the most probable magnitude (mass $\ge1/S_0$) with its two-point prior. The conditional tape law is common across signs, so this gives error at least $e^{-32}/(16S_0)$. Combine with Theorem~\ref{thm:full}. Conversely, sample $\min\{S_0,J\}$ targets uniformly when $M\ge64$. At most one is ambiguous. Otherwise guess.
\end{proof}
\section{What must be known about the gap?}\label{sec:unknown}

\subsection{A lower bound on the effect}

Suppose the true persistent gap magnitude is $D\in[\Delta,1/32]$, where the learner knows only the lower bound $\Delta>0$. Theorems~\ref{thm:weak} and~\ref{thm:full} and Corollary~\ref{cor:support} still hold for worst-case risk over this interval, with all design parameters and restrictions evaluated at $\Delta$. For lower bounds take $D=\Delta$. For achievability the signed mean of the ordinary contrast only increases. For the reversal test write $\zeta=D/\Delta\ge1$ and $k'=\delta-|u|/\zeta$. The adverse signed mean is $\zeta(k'-h)$, and the aligned one is at least $\delta-h$. At $k'\ge3h$ the former is at least $2h$. At $k'\le h/2$ it lies in $[-h,-h/2]$, since $\zeta(\delta-h)-|u|\ge-h$. The same ambiguity count applies.

\subsection{One policy at every gap}\label{sec:policy}

Now let $D$ range over $\Gall=(0,\bd]$, with signal $a=Dr/n$. Evaluate $q,v,M$ at $D$, and put
\begin{align*}
 F_B(D)&=1+B(q+v+\log M),\\
 \Mstar&=1+\lfloor\log_2\max\{1,\delta/\sigma\}\rfloor,\\
 \Lstar&=1+\log \Mstar .
\end{align*}
For an interval $I\subseteq\Gall$, define
\[
 \Eff_B(I)=\sup_\pi\inf_{D\in I}
 \frac{-\log R_\pi(D)}{F_B(D)} ,
\]
where $R_\pi(D)$ is worst-case risk at $D$ under the cap. One policy knows $I,n,r,B,\delta$ and cannot use the actual $D$. Replacing $F_B$ by the optimal known-gap exponent changes the ratio only up to constants by Theorem~\ref{thm:full}. Write $\tau=\sigma\sqrt{\Lstar}$ and let $\Gplus=\{D\in\Gall:Dr/n\ge\delta\}$.

\begin{theorem}[Price of adaptation]\label{thm:adapt}
Suppose $0<\delta\le r/(64n)$, so the maximum signal is at least $2\delta$. Then
\begin{align*}
 \Eff_B(\Gall)&\asymp 1/\Lstar \quad (B\ge1),\\
 \Eff_B(\Gplus)&\asymp 1 \qquad\ \ (B\ge2).
\end{align*}
The constructions attain the respective lower bounds whenever the interval in question is nonempty. Only the all-gap converse here uses the slack above cancellation.
\end{theorem}

At $\delta=1/64$ and $r=n$, the best uniform fraction over all gaps has asymptotic order $1/\log\log n$, even for growing $B$. For perspective, $\Lstar$ is about $3.7$ at $n=2^{40}$ and $4.3$ at $n=2^{64}$. The hidden constants preclude a numerical reading of this ratio.

\paragraph{One-pair refinement.}
Under the same slack assumption,
\[
 \Eff_1(\Gplus)\asymp
 \frac{1+\log(1+\log\Lstar)}{\Lstar}.
\]
A single pair must serve two purposes, spreading the action near cancellation and exploiting any large margin. Appendix~\ref{app:one} proves this asymptotic refinement. The construction needs $\Lstar\ge16^4$ even for two targets.

\begin{namedproof}{Theorem~\ref{thm:adapt}, constructions}
The sign of the average at $d=r$ with fresh fair orientations has exponent at least $c[1+B(q+v)]$ without knowing either $D$ or $\delta$. Since $M>1$ implies $q\ge1/5$, this gives the all-gap lower bound and suffices on both intervals for $\Mstar<1024$.

\paragraph{Two groups at or above cancellation.}
Take $\Mstar\ge1024$. On $\Gplus$ write $g=a-\delta\ge0$. Here $M=\Mstar$ and $q\le2+2v$, so $F_B(D)\asymp B(v+\Lstar)$. For $B\ge2$ use $B_1=\lfloor B/2\rfloor$ pairs at $r$. If the absolute average contrast there reaches $\tau$, report its sign. Otherwise take a majority of reversal decisions on the remaining pairs at nominal gap $D_\ast=\delta n/r$. Both groups can be scheduled in advance.

Conditional on orientations the first signed means are at least $g$. A wrong first decision has probability at most
\[
 e^{-B_1 n(g+\tau)^2}\le e^{-B(v+\Lstar)/3}.
\]
For $g\ge2\tau$ even reaching the second group has probability at most $e^{-B_1 v/4}$. For $g<2\tau$ we have $v<4\Lstar$ and the independent second group has error at most $(40/\Mstar)^{(B-B_1)/2}$ by Section~\ref{sec:scales} and the minimum-gap argument. In each case both bounds are below $1/4$, so their sum is at most the square root of the larger bound. This gives an exponent of order at least $B(v+\Lstar)$.
\end{namedproof}

\subsection{An obstruction across the boundary}\label{sec:weighted}

The remaining question is whether some other policy works over the full interval. We compare errors at two different gaps, allowing the nuisance distribution to differ between them.

\begin{lemma}[Weighted overlap]\label{lem:weighted}
Let $D_\ell<D_h$ with corresponding signals $a_\ell,a_h$ and $w=2\delta-a_\ell-a_h\in(0,\delta]$. Set $K=\delta/w$. Every common policy satisfies
\[
 R_\pi(D_\ell)+K^B R_\pi(D_h)\ \ge\ (31/64)^B.
\]
\end{lemma}
\begin{proof}
Use the symmetric centers indexed by $U$ in Section~\ref{sec:strong}. Independently per pair, under the low positive gap draw $U$ uniformly on the two strips of width $w$ just inside $\pm\delta$. Under the high negative gap draw $U'$ uniformly on $[-\delta,\delta]$. For each action match
\begin{align*}
 U&=-s(\delta-x),\qquad 0\le x\le w,\\
 U'&=U+s(a_\ell+a_h)d/r.
\end{align*}
The image is admissible since $x+(a_\ell+a_h)d/r\in[0,2\delta]$. Both slot means agree. The full pair laws have TV at most $32\bd^2=1/32$, by comparing each slot with the binomial of its mean as in Lemma~\ref{lem:overlap}. The low strip has mass $1/2$. Multiplying the high density by $K$ matches the low density throughout this translation. Thus the conditional laws $P,Q$ satisfy $\sum_y\min\{P(y),K Q(y)\}\ge31/64$. The priors were fixed before selecting the action. As in Section~\ref{sec:strong}, multiply conditional minima along the history. Each padded step contributes one since $K\ge1$. Integrating the common tape gives the bound on the weighted error sum.
\end{proof}

\begin{namedproof}{Theorem~\ref{thm:adapt}, converse}
Write $T=\delta/\sigma$. For $T\ge16$ take $t_0=\sqrt{\delta\sigma}$, $a_\ell=\delta-t_0$ and $a_h=\delta+t_0/2$. Both are feasible by the slack assumption. Then $K=2\sqrt T$, $M(D_\ell)\asymp\Mstar$ since $T/(1+\sqrt T)\ge\sqrt T/2$, and $v(D_h)=T/4$. One term in Lemma~\ref{lem:weighted} is at least $(31/64)^B/2$. In the first case the low-gap exponent is $O(B)$ against order $B\Lstar$. In the second the high-gap exponent is $O(B\log T)$ against at least $BT/4$. Both ratios are $O(1/\Lstar)$. Theorem~\ref{thm:full} supplies the constant upper bound for $T<16$ and on $\Gplus$.
\end{namedproof}

\paragraph{A finite loss without hidden constants.}
Take one pair with $n=r=10^6$, $\delta=28\sigma$, $D_\ell=25\sigma$ and $D_h=30.5\sigma$. Write $R_\ell,R_h$ for the risks of a common policy. Now $w=\sigma/2$ and $K=56$, hence
\[
 R_\ell+56R_h\ge31/64 .
\]
The high-gap sign test at full imbalance has risk at most $e^{-25/4}$ by the margin. Requiring this target forces $R_\ell>0.3762$. A design knowing the low gap attains risk below $0.2867$. It chooses $d=n$ or $0.64n$ equally with fair orientation, reversing the sign inside $|Z|/\sigma\le5$ or $14$, respectively. In fact, the known-gap bounds sharpen to $0.2775$ and $0.000483$. They imply that no policy retains four fifths of both optimal exponents. Appendix~\ref{app:gapexample} proves the inequalities. The same multiples of $\sigma$ at $n=r=4\cdot10^6$ also meet the extra slack of Theorem~\ref{thm:adapt}, which the finite argument does not use.

\paragraph{Width of the uncertainty interval.}\label{sec:window}
For $T\ge16$, any admissible interval containing both signals used in the converse has efficiency of order $1/\Lstar$. Yet a narrow window $|a-\delta|\le\tau$ permits constant efficiency for every budget. For $B\ge2$ this extends to all $a\ge\delta-\tau$ (Appendix~\ref{app:window}).

\subsection{Unknown baseline tolerance}\label{sec:drift}

Suppose instead that $D$ is known and $\delta$ unknown. Use the same efficiency definition with the infimum now over $\delta$ and the denominator evaluated at each $\delta$. Put
\[
 \mathcal L(y)=1+\log(1+\lfloor\log_2\max\{1,y/\sigma\}\rfloor).
\]

\begin{corollary}\label{cor:drift}
For fixed $a=Dr/n$, efficiency over $\delta\in[0,1/2]$ has order $1/\mathcal L(a)$. Over $\delta\in[0,a]$ its order is that for $\Gplus$, including the one-pair refinement, with $\Lstar=\mathcal L(a)$. If both $D$ and $\delta$ range freely, the order is $1/\mathcal L(\bd r/n)$.
\end{corollary}

The converse must keep the gap fixed. Four strips replace the two in Lemma~\ref{lem:weighted}, allowing a different strip at small and large magnitudes. Appendix~\ref{app:drift} gives the proof.
\section{Benchmarks and scope}\label{sec:checks}

\paragraph{What does matching buy?}
For freely varying centers, $\delta=1/2$, the weak-signal order extends to every feasible magnitude since $a\le1/32$, $v=0$ and $M=1$. At exact matching $\delta=0$ the exponent grows instead as $1+B\Delta^2r^2/n$. With $\Lambda=\Delta^{-2}\log(1/\alpha)$ for $\alpha\le1/8$, the corresponding release counts have orders $n^2\Lambda/r^2$ and $\max\{2,n\Lambda/r^2\}$, respectively, rounding up to pairs. Thus matching saves a factor of order $n$ when $n\Lambda/r^2\ge2$. At $r=n$ and $n\gg\Lambda$ the saving is of order $\Lambda$ because even the matched design uses one pair.

With labeled arm totals and $n\ge2$, the feasible allocation closest to balance gives the optimal order $\max\{1,\Lambda/n\}$ under a cap, even with freely changing centers. When full imbalance $d=n$ is prescribed, arm labels add nothing. Appendix~\ref{app:bench} supplies these bounds and treats unpaired releases.

\paragraph{Separating design from the likelihood.}
At $a=\delta>0$ the one-pair separation in Theorem~\ref{thm:full} persists for a scalar $Z=\eta m+su+G$ with independent $G\sim\mathcal N(0,\sigma^2/2)$. The reversal rule of Section~\ref{sec:scales} needs only the same tail bound. Each exact match in Section~\ref{sec:strong} gives identical normal laws. For $0\le h<\sigma/2$ the opposing endpoint means differ by $2h$, giving overlap $2\Phi(-\sqrt{2}h/\sigma)\ge2\Phi(-1/\sqrt{2})$ for the standard normal cdf $\Phi$. Thus the opportunity to choose quotas creates the gain. A lower bound for the contrast alone would miss information potentially available in both counts.

For instance, when $(n,d)=(3,1)$ and $\Delta=1/32$, centers $1/2\mp\Delta d/(2n)$ under the two signs give the same count mean and variance, yet total variation is about $1.81\cdot10^{-5}$. Appendix~\ref{app:replay} calculates this difference using the full likelihood. It also compares shared and independent center priors and labeled and pooled data.

\paragraph{Limits of the comparison.}
The finite benchmark permits arbitrary prescribed magnitudes, private adaptive orientations and early stopping. It does not include magnitudes chosen from previous observations. Our upper bound requires only independent private draws, so it separates the specified classes without isolating the value of adapting to past data. Appendix~\ref{app:sizes} allows adaptive sizes with a pair budget. Under a common rare-outcome scale $\varepsilon$, the noise scale becomes $\sqrt{\varepsilon/n}$ (Appendix~\ref{app:rare}). Changing treatment effects, dependent outcomes and optimal sizes under a participant budget remain open.

\section{Related work}\label{sec:related}

\paragraph{What is observed.}
In generalized linear best-arm identification an arm's covariates specify its mean reward \citep{kazerouni}. Here quotas determine an entire convolution of Bernoulli laws. Ecological inference uses this two-binomial convolution with given margins \citep{wakefield2004,eisinga2008}. We choose the margins before observing the totals. Subset sums \citep{rejwan2020}, delayed aggregate rewards \citep{pike2018} and federated arm totals \citep{federated2024} pool different objects. The selector argument in Section~\ref{sec:weakproof} extends a Bernoulli decomposition used by \citet{chen2022} by keeping a common parameter hidden. The equal-mean comparison in Appendix~\ref{app:bin} is a self-contained version of the approximation studied by \citet{ehm1991}.

\paragraph{Changing levels.}
\citet{zierahnshift} consider fixed-confidence identification with one chosen-arm observation per shift. Their complexity adds a squared level bound to the variance and divides by the squared gap. In $(\sigma^2+\delta^2)/a^2$, the discrepancy between paired reports replaces the level bound. Their weighting and smooth prior motivate our weak-signal analysis. \citet{kim} uses orthogonalized regression for semiparametric identification. Related work studies nonstationary linear experiments \citep{xiong2024} and the best cumulative linear arm \citep{maynard2026}. Our sign persists. Changing the quotas changes both the expected contrast and the noise law.

\paragraph{Randomized designs and testing.}
The scheduler and the test share a draw hidden from the choice of centers. \citet{modak} distinguish different forms of shared randomness in adversarial channel testing with asymmetric error exponents. \citet{brandao2020} give a two-sided asymptotic testing exponent for convex sets of distributions on a finite alphabet.

To see the latter connection, fix $n,\Delta,\delta$ and a law for independent, identically distributed allocations. Under each sign take the convex hull of joint laws of the allocation and counts over admissible center pairs. These sets are compact by continuity and finite dimensionality. Each mixture draws centers independently of the current allocation. The adversarial guarantee of \citet[Theorem~7]{brandao2020} covers all fixed sequences. Conversely, the worst-case error dominates the average under independent draws from a minimizing pair of mixtures. Ordinary Chernoff testing for that pair gives the reverse exponent bound as $B$ grows. Taking the maximum instead of the sum of the two errors changes risk by at most a factor of two. This reduction fixes the allocation law. Our comparison optimizes the design against centers fixed in advance and applies even for one pair.

\paragraph{Competing with a known-gap rule.}
\citet[Sec.~III-C]{feder2002} propose targeting a uniform fraction of the optimal testing exponent. \citet{degenne2023} shows that common optimal rates can fail for two Bernoulli arms. \citet{goldbergerbudget} studies competition with a static oracle as the number of arms grows. Our oracle chooses both allocation and test at a known gap under worst-case baselines. Even at fixed $B$ and two arms, the attainable fraction can vanish as $n$ grows.

\section*{Reproducibility}
\addcontentsline{toc}{section}{Reproducibility}
All calculations use synthetic probabilities and counts. The code for Appendix~\ref{app:replay} uses only the Python standard library. The repository is
\begin{center}
\small\url{https://github.com/sehejjain/pooled-bandit-drifting-centers}
\end{center}
At \href{https://github.com/sehejjain/pooled-bandit-drifting-centers/tree/765c496187e242a3fa0505dc9219c2952a276ab8}{revision \texttt{765c496187e2}}, run \texttt{python3 -I -B checks/verify.py} to reproduce the reference outputs and \texttt{python3 -I -B quota\_example.py} to evaluate Table~\ref{tab:example}.
The 17 deterministic programs check examples and selected steps of the proofs. The polynomial check starts from the displayed integers and certifies them independently of the exploratory fit. The examples alone do not establish the uniform guarantees.

\section*{Use of generative AI}
\addcontentsline{toc}{section}{Use of generative AI}
OpenAI GPT-6.3 Astra contributed to research questions, proof development, the polynomial construction, literature comparisons, programming, drafting and revision, including the tables and the code for Figure~\ref{fig:rule}. Internal model critiques contributed arguments on gap uncertainty, coupling, variable sizes, rare outcomes and the Gaussian comparison. OpenAI GPT-6.2 Sol implemented checks of count laws, policies and finite inequalities. Rechecking a model's own suggestions does not independently validate them. The calculations require no model access.

\phantomsection

\clearpage
\appendix
\numberwithin{equation}{section}
\numberwithin{table}{section}
\section{Details of the smoothing bounds}\label{app:variation}

\paragraph{Square-root variation for the beta-binomial.}

Write $c_k=30/\prod_{i=1}^5(k+i)$ and $v_x=(x+1)(k-x+1)$ for $0\le x\le k$. Then $\sqrt{b_k(x)}=\sqrt{c_k}\sqrt{v_x(v_x+k+3)}$. The derivative of $\sqrt{v(v+k+3)}$ is decreasing and at most $5/4$ for $v\ge k+1$ (at the left endpoint its square is $1+(k+3)^2/[4(k+1)(2k+4)]$). The sum of the squared interior increments of $v_x$ is $\sum_{x=1}^k(k+1-2x)^2=k(k^2-1)/3$. The exterior increments contribute $2b_k(0)=4c_k(k+1)(k+2)$. Thus
\[
 G_k\le c_k\left(\tfrac{25}{48}k(k^2-1)+4(k+1)(k+2)\right)\le16/(k+1)^2 .
\]
After clearing denominators the second inequality is equivalent to nonnegativity of
$(3k^4+707k^3+5373k^2+15037k+13440)/8$.

\section{A self-contained equal-mean estimate}\label{app:bin}

Consider independent Bernoulli probabilities $p_i\in[1/8,7/8]$ of spread at most $\Delta$ and mean $\bar p$. We give a coarse elementary version of the binomial approximation studied by \citet{ehm1991}. Let $F(t)$ be the count law along $p_i(t)=\bar p+t b_i$ with $b_i=p_i-\bar p$. Write $F_{-i}$ and $F_{-i,-j}$ for laws with those bits omitted at $t$, and $\nabla$ for convolution with a point mass at one minus a point mass at zero. For $n=1$ the claim is exact. Otherwise $\sum_i b_i=0$ gives
\[
 F'(t)=\sum_i b_i\nabla(F_{-i}-F_{-1})
      =t\sum_{i\ne1} b_i(b_1-b_i)\nabla^2 F_{-i,-1}.
\]
For $B_k^{(0)}=\Bin(k,1/2)$ and $n'=k+2$, the signed density of $\nabla^2 B_k^{(0)}$ relative to $B_{k+2}^{(0)}$ is
$4[(2x-n')^2-n']/[n'(n'-1)]$ by binomial coefficients. Its absolute first moment is at most $8/(k+1)$ since $\E_{B_{k+2}^{(0)}}(2x-n')^2=n'$. Select a fair component with probability $1/4$ independently in each of the $n-2$ bits, conditioning on selectors and residual outcomes. The remaining shifted binomial has $K_2\sim\Bin(n-2,1/4)$ trials before conditioning. Consequently $\|\nabla^2 F_{-i,-1}\|_1\le8\E[1/(K_2+1)]\le32/(n-1)$. There are $n-1$ terms and $|b_i|,|b_1-b_i|\le\Delta$. Integration gives
$\TV(F(1),F(0))\le\frac12\int_0^1 32t\Delta^2\,dt=8\Delta^2$.

\section{Unpaired, matched and labeled releases}\label{app:bench}

In this appendix the index $t$ counts releases, including both members of a pair. Set
\[
 W_2=\sum_t d_t^2/n_t^2,\quad W_1=\sum_t d_t^2/n_t,\quad
 W_{\mathrm{lab}}=\sum_t A_t B_t/n_t ,
\]
where $A_t,B_t$ are the numbers assigned to the two arms. The following lower bounds permit adaptive actions and finite-horizon stopping with the indicated pathwise caps. Upper bounds use fixed schedules of sizes and magnitudes.

\paragraph{Freely varying, unpaired centers.}
At each slot set the signed imbalance to $s_t|d_t|$ with independent fair $s_t$. Sum
$(|d_t|/n_t)s_t(Y_t/n_t-1/2)$. Its mean is $\theta W_2/2$ and the sum of squared range widths is $W_2$. Hoeffding's inequality gives sign error at most $\exp(-\Delta^2 W_2/2)$. For $W_2\le Q_2$, take the independent prior of Lemma~\ref{lem:weak} at $\delta=1/2$. Slot loss is at most $512\Delta^2d_t^2/n_t^2\le1/2$. Section~\ref{sec:paths} now gives risk at least $\tfrac14\exp(-2048\Delta^2 Q_2)$.

\paragraph{Equal centers within pairs.}
Section~\ref{sec:upper} at $\delta=0$ gives risk at most $\exp(-\Delta^2W_1/2)$ since $W_1$ counts both members. For $W_1\le Q_1$ restrict to the constant center $1/2$. Repeat the group calculation in Lemma~\ref{lem:weak} with fair selector probability $1/2$ and density lower bound $1/2$, valid since now all probabilities are in $[1/4,3/4]$. This gives group KL at most $16\Delta^2/(\ell+1)$ and slot KL at most $32\Delta^2d_t^2/n_t$. By $\rho\ge e^{-\KL/2}$ and Section~\ref{sec:paths}, risk is at least $\tfrac14\exp(-32\Delta^2 Q_1)$.

\paragraph{Labeled arm totals.}
For nonempty arms weight the difference of their sample means by $A_t B_t/n_t$. Omit empty-arm releases. The sum has mean $\theta W_{\mathrm{lab}}$ and sum of squared individual ranges $W_{\mathrm{lab}}$. Its error is at most $\exp(-2\Delta^2W_{\mathrm{lab}})$. At center $1/2$ each labeled bit has KL at most $(16/3)\Delta^2$ by the chi-squared bound for two Bernoulli laws in $[1/4,3/4]$. Revealing all bits and using Section~\ref{sec:paths} yields risk at least $\tfrac14\exp(-(16/3)\Delta^2N)$ for $\sum_t n_t\le N$. At size $n\ge2$ the closest feasible allocation to equality has $A_t B_t/n=(n^2-d_t^2)/(4n)\asymp n$ because $|d_t|\le1$ there. These bounds imply the labeled rate in Section~\ref{sec:checks}. All upper bounds allow guessing if the weight is zero.

\section{Exact computations and controls}\label{app:replay}

\paragraph{Original experiment.}
For $X\sim\mathrm{Beta}(3,3)$ we use $\E X^j=60/[(j+3)(j+4)(j+5)]$. Multiply the linear generating factors $1-p_i(X)+p_i(X)z$ and integrate each coefficient in $z$ by these moments. Under a shared center, multiply the conditional laws before integrating. Under independent centers, integrate first. For labeled feedback use separate count coordinates. Add probabilities along equal totals to recover the pooled law. Optimal equal-prior error is half the sum of the smaller sign probabilities. Table~\ref{tab:checks} compares these errors at identical marginal center priors.

\begin{table}[ht]
\centering
\caption{Exact likelihood errors rounded to six places at $\Delta=1/32$ and $\mu=1/4+X/2$. The left comparison uses two pooled counts with imbalances $+1,-1$. The right uses one release with imbalance $+1$. These are prior averages.}
\label{tab:checks}
\begin{tabular}{@{}rcccc@{}}
\toprule
 & \multicolumn{2}{c}{Two releases} & \multicolumn{2}{c}{One release}\\
\cmidrule(lr){2-3}\cmidrule(l){4-5}
$n$ & Shared & Independent & Pooled & Labeled\\
\midrule
 9 & 0.494098 & 0.494870 & 0.496265 & 0.460954\\
17 & 0.495675 & 0.496620 & 0.497601 & 0.447046\\
33 & 0.496883 & 0.497934 & 0.498564 & 0.426900\\
\bottomrule
\end{tabular}
\end{table}

For both signs at $\Delta\in\{1/64,1/32\}$, every $n=1,\ldots,8$ and every feasible signed imbalance, mask enumeration agrees exactly with polynomial integration. Eight balanced sign comparisons coincide. The original stopped policy at $\Delta=1/32$ starts with size three and a fair orientation of magnitude one, stops at counts zero and three and chooses $(n,d)=(4,2)$ or $(5,-1)$ after counts one or two, respectively. The 26 histories satisfy $W_2\le13/36$. The certified transcript affinity exceeds the minimum product bound $119/144$. For a rational product $A/B$, each square root is rounded down as $10^{-30}\lfloor\sqrt{\lfloor10^{60}A/B\rfloor}\rfloor$.

\paragraph{Additional checks.}
We repeat both integrations for prior widths in $[0,1/2]$, check conditional mask bounds and include incorrect selector probabilities and incorrect residual scaling as negative controls. The shifted-center example in Section~\ref{sec:checks} uses deterministic probabilities in the generating factors. The two means equal $n/2$ and both variances equal $n[1-\Delta^2(1-d^2/n^2)]/4$. In particular, its small positive TV is computed directly, without subtracting rounded affinities.

The paired policy check uses a size-three pair, stops on a tie and otherwise chooses the next design from the two counts, with orientation probabilities depending on the first orientation. More precisely, start at $(n,d)=(3,1)$ with a fair orientation. Move to $(4,2)$ if $Y_1>Y_2$ and to $(7,1)$ if $Y_1<Y_2$. The chance of a positive second orientation is $2/3$ after a positive first orientation and $1/4$ otherwise. Use $\Delta=1/32$. At each $\delta\in\{0,1/32,1/2\}$ the pathwise sum of $d_i^2/(n_i+n_i^2\delta^2)$ is at most two. The check brackets affinities by integer square roots, verifies path products for these instances and compares separate and merged counts. Its pair loss bound $8q_i$ is checked only for the enumerated cases.

For the scale decision rule, take $\delta=\Delta=1/32$, $r=n$, $n=2^{4l}$ for $l=8,12,20,36,68$. Retain geometric targets down to the more conservative cutoff $n^{-1/4}$. They lie exactly on the grid. Check the affine observation intervals at the endpoints of $[0,h/2]$ and $[3h,\delta]$ under both orientations and signs, with perturbations up to $h/4$. These are rational interval checks, with no simulation of large cohorts. At $k=0$ a sign-only rule fails on the adverse orientation throughout the small-noise event. At full prescribed magnitude the two-point prior has a common fair-bit component of mass $1/2$, giving one-pair error at least $1/4$. A further thirty parameter cases check rounding on odd and even grids, the cutoffs in $M$, both branches of the overlap proof and the larger-gap margins. Two size-five controls enumerate full likelihoods with two or three available magnitudes and a prior targeting the most probable one.

\paragraph{Adaptation.}
Across 1,020 thresholds we check stochastic dominance for fixed orientations and reflection for fair orientations, including mixed allocations. A fixed-orientation control breaks the fair-tie guarantee. We check 84 cases for the narrow crossing window. For six budgets we check the split rule at normalized margins $g/\tau$ of zero, one, $1.99$, two, $2.01$ and eight. An exact size-16 example with a one-unit count threshold verifies the decomposition into a wrong first decision and a second-group error on the complementary undecided event. This example tests the logic of the decision, outside the large-$\Mstar$ regime. For one pair, rational enclosures of $\log\Mstar$ verify the placement of the two gaps and the matching strips. A separate calculation treats $\Lstar$ as a dimensionless input at six dyadic values and checks rounding, target separation and 222 large-gap margins. These are checks of inequalities in the proof, not simulated cohorts.

\paragraph{Different gaps.}
For Lemma~\ref{lem:weighted}, form the joint generating polynomial of the two counts conditional on $U$ and integrate with the moments of each uniform strip. Four small instances give eighteen actions. For each action check both slot means under translation, TV at three locations and the weighted overlap of the full mixtures. A two-pair example at $n=r=3$ uses $D_\ell=1/64$, $D_h=1/32$ and $\delta=1001(D_\ell+D_h)/1002$. The first magnitude is three with fair orientation. Stop at a tie, use $(s,d)=(1,1)$ if $Y_1>Y_2$ and $(-1,3)$ otherwise. The 392 terminal histories include eight early stops. The product of weighted minima is checked on each path with $K=1001/1000$. Overwide strips, incorrect translations and infeasible actions supply negative controls.

\paragraph{Unknown drift.}
In the four-strip construction, integrate the joint law on each strip, testing 16 actions at three small designs and matching the means at each endpoint and midpoint. The small designs treat $0<t\le 2a/3$ as a free input for the overlap calculation. The stopped example uses $n=r=4$, $D=1/32$, $t=1000D/1501$ and $K=1001/1000$. With a fair first orientation at $d=r$, stop on a tie and otherwise choose $(s,d)=(1,2)$ if $Y_1>Y_2$ and $(-1,r)$ if $Y_1<Y_2$. There are 1,010 terminal histories including ten stops after one pair. Separate dyadic checks impose $t^2=a\sigma$ and verify the margin and scale counts, through $n=2^{138}$ using only scalar arithmetic.

\paragraph{Two magnitudes.}
For Proposition~\ref{prop:finite}, convolve the two arm-specific binomials in each slot at sizes $4,8,12$. Seven relative drifts, both signs, both orientations and both magnitudes yield 168 conditional laws. A further 168 use interior caps $(n,r)$ of $(6,4),(8,4),(12,8)$, including 84 checks of the product binomial replacement at $d=r$. The cases include slots at the permitted center endpoints. Verify the sign error against half the swapped overlap, the distance rule against its squared-distance bound and the combined envelope. The large-size comparisons use the reciprocal of $\sum_{j=0}^{16}z^j/j!$ as a rational upper bound on $e^{-z}$ at the endpoints of~\eqref{eq:finite}. These coarser checks give upper bounds of $0.241348$ at $N=5$ and $0.225068$ at $N=8$ for the pure cap. Adding $1/80$ for the interior cap gives $0.237568$ at $N=8$. The sharper mixed bound in Proposition~\ref{prop:finite} uses the two-probability estimate of Appendix~\ref{app:tighter}. No participants or model-generated measurements enter the calculation.

\paragraph{A separate geometric example.}
Take $\delta=\Delta=1/32$, $n=r=2^{36}$ and one pair. Choose $h$ uniformly from $\{2^{-8},2^{-11},2^{-14}\}$ and use $d=n(1-h/\delta)$ with a fair independent orientation. All three magnitudes are even integers. Since the ratio is eight, the ambiguity intervals in Section~\ref{sec:scales} are disjoint. Only the adverse orientation can fail at an ambiguous scale on the small-noise event. The error is at most $1/6+2e^{-16}<0.167$, since $nh^2/16\ge16$. This calculation checks the original geometric rule. Proposition~\ref{prop:finite} uses different decisions at smaller sizes.

\paragraph{Further certificates.}
The sharper one-pair calculation checks 378 two-probability approximations and 45 aligned moment and error bounds. For two pairs the calculation verifies 325 tail derivatives, 360 binomial coupling comparisons and both exact fair tails at the decision threshold. It bounds the five intervals of Appendix~\ref{app:two} using rational arithmetic. For a prescribed schedule of magnitudes four and two, a separate size-four example checks the product lower bound on 1,010 stopped or complete histories. For every budget, Appendix~\ref{app:polynomial} specifies the rational polynomial checks in full. For the simpler rule at larger sizes, 96 endpoint tests and 1,560 signed score products check the decision and its logistic bound. The finite two-gap check covers the entire discrepancy interval by affine bounds, explicitly testing the threshold equalities. It verifies both admissible sizes and the exponent comparison by fifth powers.

The variable-size checks cover 5,599 fractional-cap actions (including 84 zero-cap controls) and 18,942 absolute-cap actions, plus a stopped policy with 498 terminal histories. The rare-outcome calculation checks 2,232 weighted second differences, 243 mixture information bounds and 81 mixture affinity comparisons. The conditional laws include the reflected interval and scales down to $1/65536$. All these checks concern the stated deterministic examples and selected proof steps. They do not certify the general theorems.

\section{Finite comparisons for one, two and many pairs}\label{app:finite}

\subsection{The prescribed benchmark and the cost of mixing}\label{app:tighter}

\begin{namedproof}{Proposition~\ref{prop:finite}, lower bound and mixed cap}
Let $d_1,\ldots,d_B$ be a deterministic schedule known before the learner randomizes. Independently for each pair put equal prior mass at the two discrepancies $U_i=\pm\Delta d_i/n$, using the symmetric centers from Section~\ref{sec:strong}. All draws are admissible since $\Delta d_i/n\le\delta$. Under either orientation, the matched half of the mixtures has identical slot means under the two signs. The equal-mean bound in Lemma~\ref{lem:overlap} gives conditional overlap at least $(1-32\Delta^2)/2\ge31/64$. Multiplying along paths with overlap one after stopping gives the preliminary risk bound $\tfrac12(31/64)^B$. We sharpen it below to $(0.49894)^B/2$ as in Proposition~\ref{prop:finite}. Both bounds allow private adaptive orientations. A schedule drawn secretly, even before the first pair, is outside this benchmark.

At $d=n$ and $\delta=\Delta$, the matched count laws coincide exactly. For one pair this gives a lower bound of $1/4$. In fact the prior's Bayes risk is strictly larger. The common half is uninformative. In the other half, the two ordered binomials have parameters $1/2\pm\Delta$ and swap between signs. Subtract the common measure in the overlap, then complement the second count. For $V\sim\Bin(2n,1/2+\Delta)$ the exact prior error is
\[
 \tfrac14+\tfrac12\big[\Pr\{V<n\}+\tfrac12\Pr\{V=n\}\big].
\]
The last term in brackets is positive at finite $n$.

For a tighter bound at all magnitudes, repeat Appendix~\ref{app:bin} with a fair component of probability $\kappa$ in every bit, so the probabilities must lie in $[\kappa/2,1-\kappa/2]$. This interval also contains the interpolation to their mean. For at most two distinct probabilities the coefficients $b_i(b_1-b_i)$ are all nonpositive. Since $\sum_i b_i=0$,
\[
 \sum_{i\ne1}|b_i(b_1-b_i)|=\sum_i b_i^2\le n\Delta^2/4 .
\]
The inequality is the variance bound for an interval of width $\Delta$. The second-difference norm is at most $8/[\kappa(n-1)]$. Integration of the derivative therefore costs at most
\[
 \epsilon_\kappa=\frac{n\Delta^2}{2\kappa(n-1)} \qquad (n\ge2)
\]
in TV per slot. In the matched part of the prescribed prior, each bit is in $[15/32,17/32]$. For $n\ge4096$, four replacements and the half weight give conditional overlap at least
\[
 \tfrac12-2\epsilon_{15/16}\ge\tfrac12-\frac{4096}{4095}\frac{16}{15\cdot32^2}>0.49894.
\]
This holds for each publicly fixed magnitude and either orientation. With independent prior draws the path argument gives risk above $(0.49894)^B/2$, in particular above $0.24947$ for one pair and $0.12447$ for two. The condition $N\ge4$ ensures $n\ge4096$.

For the upper bound with $r<n$, at $d=r$ all probabilities lie in $[15/64,49/64]$. Replace the two counts by the binomials of the same means and use the swap argument of Section~\ref{sec:single}. The half-cap calculation is unchanged. The total allowance is $(4/5)2\epsilon_{15/32}<0.0017$ when $n\ge4096$, compared with $(4/5)16\Delta^2\le1/80$ using the coarser estimate. At $N=8$, expression~\eqref{eq:finite} is below $0.225068$. It decreases thereafter.
\end{namedproof}

\subsection{A sufficient threshold of four for pure allocations}\label{app:four}

\begin{namedproof}{the one-pair upper bound}
Let $r=n$, $N\ge4$ and retain the rule with probabilities $4/5,1/5$. Write $R$ for its error at fixed sign and centers. If $x=Nb^2\ge1/16$, substituting $N=4$ in the envelope in Section~\ref{sec:single} can only increase it at fixed $x$. Evaluating at $1/16$ and $3/2$ gives $R<0.24830$.

For $x\le1/16$, keep the aligned full-cap exponential $e^{-N(2-b)^2}\le e^{-14}$. At half cap consider the aligned orientation, where $W=\eta Z/\delta$ has mean $3/2-b$. For $y=W-3/2$ the conditional error given the observation is at most $2y^2-(y_+)^2$. Indeed the squared-distance denominator is at least one when $y\ge0$, and at least $1/2$ everywhere. The distance to the correct set is at most $|y|$.

Let $X=\sqrt N(W-\E W)$ have variance $s_X^2$. It is a sum of $2n$ independent centered terms bounded in absolute value by $1/\sqrt n$, with $1/4\le s_X^2\le1/2$ by the bit probabilities. Expanding the fourth moment gives $\E X^4\le3s_X^4+s_X^2/n\le4s_X^4$. Interpolating the first and fourth moments gives
$\E|X|\ge(\E X^2)^{3/2}/(\E X^4)^{1/2}\ge s_X/2$.
Thus $\E X_+=\E|X|/2\ge s_X/4$. By Jensen the aligned error is at most
\[
 \frac{2x+2s_X^2-(s_X/4-\sqrt x)_+^2}{N}.
\]
This increases with $s_X$. Average at $s_X=1/\sqrt2$ with the adverse bound $(2x+1)/N$. Using $e^{-x}\le1-7x/8$ on this interval gives
\[
 5R\le \tfrac54+e^{-14}-\tfrac38 x-\tfrac18(1/\sqrt{32}-\sqrt x)_+^2
 \le \tfrac54+e^{-14}-\tfrac3{1024}.
\]
The last step minimizes a quadratic in $\sqrt x$ on each piece. Hence $R<0.24942$. This sufficient condition gives a small strict gap at $n=4096$ and $\Delta=\delta=1/32$. It does not locate the first possible improvement.
\end{namedproof}

\subsection{A threshold rule for two pairs}\label{app:two}

\begin{namedproof}{Proposition~\ref{prop:finite}, two pairs}
Take $n=r=8192$ and $\Delta=\delta=1/32$. Use full imbalance and a fair orientation first. For $C=s(Y_1-Y_2)$, use its sign if $|C|>160$, deferring otherwise, including at equality. On deferral use the one-pair rule of Section~\ref{sec:single} with fresh independent choices on the second pair. Both actions can be scheduled in advance.

Conditional on the first orientation, $\eta C$ is a difference of two independent size-$n$ binomials with probabilities $p\ge p'$. Lowering $p$ to $p'$ by common uniforms can only increase a negative tail. The difference then has the law of a sum $S_n$ of $n$ steps on $(-1,0,1)$ with probabilities $(\gamma,1-2\gamma,\gamma)$, where $\gamma=p'(1-p')\le1/4$. Differentiating the convolution in one coordinate at a time gives, for $j\ge1$,
\[
 \frac{d}{d\gamma}\Pr\{S_n\ge j\}
 =n\big[\Pr\{S_{n-1}=j-1\}-\Pr\{S_{n-1}=j\}\big]\ge0.
\]
To see the sign, start from a point mass at zero. Each convolution preserves symmetry and decreasing masses away from zero. At a positive index the new adjacent difference is a convex combination of three old differences. At zero, writing the old masses as $w_i$, the new difference is
$(1-3\gamma)(w_0-w_1)+\gamma(w_1-w_2)\ge0$.

In the fair case $\gamma=1/4$, $S_n$ has law $\Bin(2n,1/2)-n$. Symmetry thus bounds the negative tail. At $j=160$, including the boundary mass and bounding the consecutive ratios by $(n-j)/(n+j+1)$ gives
\[
 \Pr\{\eta C<-j\}\le \binom{2n}{n-j}4^{-n}\frac{n+j+1}{2j+1}<0.008.
\]
For $b=1-|u|/\delta$ in the first pair, the signed means in units of $n\delta$ are $c=b,2-b$. The cutoff in those units is $t_0=5/8$. The first decision can be wrong with probability at most $\min\{0.008,e^{-8(c+t_0)^2}\}$. Deferral requires $\eta C\le160$, of probability at most $e^{-8(c-t_0)_+^2}$ by Hoeffding. With fixed centers the second-pair error conditional on deferral is below $0.2251$ by~\eqref{eq:finite}. Thus the conditional contribution is bounded by
\[
 H(c)=\min\{0.008,e^{-8(c+t_0)^2}\}+0.2251e^{-8(c-t_0)_+^2}.
\]
This function is nonincreasing. On $b\in[l,u_0]$ the orientation average is bounded by $[H(l)+H(2-u_0)]/2$. Partition $[0,1]$ at $(0,16,23,26,29,32)/32$. The respective upper bounds rounded up are
$0.116797$, $0.116160$, $0.113863$, $0.104364$ and $0.096315$. For instance, bound each $e^{-z}$ by the reciprocal of the Taylor sum for $e^z$ through degree 64. All are below $0.1168$. Even the coarser prescribed lower bound $\tfrac12(31/64)^2=961/8192$ separates the rules. The sharper lower bound exceeds $0.12447$.
\end{namedproof}

\subsection{A polynomial certificate for every budget}\label{app:polynomial}

\begin{namedproof}{Proposition~\ref{prop:finite}, every budget at $N\ge8$}
Give the two signs positive costs with product at least one. This prevents making both costs small by rescaling. More importantly, the constraint survives multiplication across pairs and makes the sum of the two cumulative costs at least two. A polynomial of degree twelve lets us control the expected cost using only twelve moments.

Let $\omega=d/r$ equal $1$ with probability $5/6$ and $1/2$ otherwise. Use fresh independent fair orientations and independent choices across pairs. Set $C_\omega(z)=f_\omega(z-\omega)$, where
\[
 f_\omega(x)=10^{-5}\sum_{j=0}^{12} c_{\omega,j} x^j .
\]
To choose the coefficients, we replaced the normalized noise at $N=8$ by $G\sim\mathcal N(0,v_0)$. We sought to minimize the maximum of $\E f_\omega(S t+G)$ over $t=|u|/\delta\in\{0,1/30,\ldots,1\}$ and $v_0\in\{0,1/64,\ldots,1/16\}$, with $G=0$ at zero variance. We averaged over independent $\omega$, a fair sign $S$ and $G$. At 281 equally spaced $z$ in $[0,3.6]$ and at $4,5,6,9,16$ we imposed positivity and $C_\omega(z)C_\omega(-z)\ge1$ for each magnitude. Rounding the fitted $f_\omega$ coefficients to multiples of $10^{-5}$ and adding $10^{-5}(30+x^{12})$ to each polynomial gives the rows below, split after degree six. The proof checks the product on the whole line and the expectation under the Bernoulli laws. It needs no assumption about the quality of the fit.
\[
\begin{array}{c|rrrrrrr}
 \omega & c_{\omega,0}&c_{\omega,1}&c_{\omega,2}&c_{\omega,3}&c_{\omega,4}&c_{\omega,5}&c_{\omega,6}\\ \hline
 1 & 9421 & -65867 & 155372 & -73840 & -191685 & 198861 & 82529\\
 1/2 & 241963 & 23670 & -861357 & -213392 & 1400222 & 353269 & -1209178\\[2pt]
 \omega & c_{\omega,7}&c_{\omega,8}&c_{\omega,9}&c_{\omega,10}&c_{\omega,11}&c_{\omega,12}&\\ \hline
 1 & -152689 & 2310 & 49425 & -9543 & -6024 & 1776 &\\
 1/2 & -261456 & 581602 & 90185 & -146617 & -12151 & 15305 &
\end{array}
\]

\paragraph{Checking polynomial bounds.}
For a polynomial of degree at most $k$ on $[l,r']$, substitute $l+(r'-l)y$ to obtain $\sum_j a_j y^j$. Its Bernstein coefficients are
\[
 \beta_i=\sum_{j=0}^i a_j\binom{i}{j}\big/\binom{k}{j},\qquad 0\le i\le k .
\]
Their minimum and maximum bound the polynomial since the binomial theorem gives $\sum_i\beta_i\binom{k}{i}y^i(1-y)^{k-i}$. All subdivisions below have equal lengths. The indicated comparisons use only rational arithmetic.

First consider $C_\omega(z)C_\omega(-z)-1$ as a degree-twelve polynomial in $z^2$. For both rows its Bernstein coefficients on each of 128 subintervals of $[0,8]$ exceed $0.00039$. Its ordinary coefficients after substituting $z^2=8+y$ exceed $0.00031$. This proves the product bound on the whole line. Each $C_\omega$ is positive since $C_\omega(0)>0$ and there are no real zeros.

For $e=\pm1$ let $\Pi_e=\prod_i C_{\omega_i}(eZ_i/\delta)$. Recommend A with probability $\Pi_{-1}/(\Pi_{+1}+\Pi_{-1})$. At sign $\eta$ the conditional error is $\Pi_\eta/(\Pi_{+1}+\Pi_{-1})\le\Pi_\eta/2$ by the arithmetic--geometric mean inequality. By independence at fixed centers it remains to show $\E C_\omega(\eta Z/\delta)<0.483$ per pair.

\paragraph{A bound on the moment coefficients.}
Condition on $\omega,s$ and set $x=\eta s u/\delta\in[-1,1]$. Then $\eta Z/\delta=\omega+x+W$ for a sum $W$ of $2n$ independent centered terms bounded in absolute value by $b=1/256$. Indeed $n\delta=N/\delta\ge256$ and $n\ge8192$. Summing the Bernoulli variances gives
\[
 \E W^2=V-\omega x/n,\qquad
 V=\frac{\mu_1(1-\mu_1)+\mu_2(1-\mu_2)-\Delta^2/2}{N}.
\]
Both $V$ and $\E W^2$ lie in $[0,1/16]$ by the bit variance bound, and $V$ is common to all actions. Also
$|\E W^3|\le n(\delta+\Delta)/(n\delta)^3\le1/32768$.
Indeed, pair the terms in opposite slots arbitrarily. They have opposite signs, their Bernoulli probabilities differ by at most $\delta+\Delta$, and $p(1-p)(1-2p)$ has derivative of magnitude at most one.

Write $M_W(t)=\E e^{tW}$ conditionally, and use formal series through degree twelve. Let $g\preceq g_0$ mean that every coefficient of $g$ is bounded in absolute value by the corresponding coefficient of $g_0$. For a centered summand $X$ of variance $v_X\le b^2/4$,
\[
 \E e^{tX}-1\preceq U=\frac{v_X t^2}{2(1-bt/3)},\qquad
 \log\E e^{tX}\preceq\frac{U}{1-U}.
\]
The first bound uses $j!\ge2\cdot3^{j-2}$ for $j\ge2$, the second the series for the logarithm. After factoring out $v_Xt^2/2$, the coefficients of $(bt)^j$ in the last majorant start at $1,1/3$. Thereafter the recurrence multiplies the previous two coefficients by $1/3$ and $v_X/(2b^2)\le1/8$, respectively, and adds them. Hence all from $j=2$ on are at most $1/4$.

Sum over the bits. Use the sharper bounds above on $(\E W^2-V)/2$ and $\E W^3/6$ for the first two nonzero coefficients. Thus
\begin{align*}
 \log M_W(t)-Vt^2/2&\preceq J(t)=
 \frac{t^2}{16384}+\frac{t^3}{196608}
 +\frac1{128}\sum_{j=4}^{12} b^{j-2}t^j,\\
 M_W(t)-e^{Vt^2/2}&\preceq R(t)=e^{t^2/32}\big(e^{J(t)}-1\big).
\end{align*}
For the second line, factor out $e^{Vt^2/2}$ and expand the exponential of the remainder.

\paragraph{Averaging the costs.}
The conditional expectation is exactly $\sum_{j=0}^{12} f_\omega^{(j)}(x)[t^j]M_W(t)$ by Taylor expansion. To bound the cost of replacing $M_W(t)$ by $e^{Vt^2/2}$, write $y=|u|/\delta$ so $x=\pm y$ with equal weights. For $2\le j\le12$ and $\nu=\pm1$, expand $f_\omega^{(j)}(\nu y)$ in the \emph{same} Bernstein basis of degree ten on $[0,1]$, padding the ordinary coefficients with zeros. Denote its coefficients by $\beta_{\omega,j,\nu,i}$. Since the basis is nonnegative and sums to one, averaging absolute errors over $\omega$ and the orientation costs at most
\[
 \max_{0\le i\le10}
 \frac1{12}\sum_{\omega,j,\nu} w_\omega |\beta_{\omega,j,\nu,i}|\,[t^j]R(t)
 <0.000937,\qquad (w_1,w_{1/2})=(5,1).
\]
The maximum occurs at $i=7$. To reproduce the comparison, the coefficients $a_i$ of $e^{J(t)}$ start at $a_0=1$ and obey $i a_i=\sum_{j=1}^i j([t^j]J(t))\,a_{i-j}$.

Let $F$ be the even part of $(5 f_1+f_{1/2})/6$. Averaging the remaining terms over magnitudes and orientations leaves, at $x=u/\delta$,
\[
 H(x,V)=\sum_{k=0}^6 F^{(2k)}(x)\frac{V^k}{2^k k!}.
\]
As $H_V=H_{xx}/2$, the maximum on $[-1,1]\times[0,1/16]$ occurs at $V=0$ or $|x|=1$. Indeed, subtract $\epsilon V$ for $\epsilon>0$. At a maximum interior in $x$ with $V>0$, even at the top edge, the $V$ derivative must be nonnegative and the second $x$ derivative nonpositive, a contradiction. Let $\epsilon$ decrease to zero.

For $H(x,0)$ as a polynomial in $x^2$ on the two halves of $[0,1]$ the degree-six Bernstein coefficients are below $0.48184$. For $H(1,V)$ as a polynomial in $16V$ on $[0,1]$ they are below $0.48197$. Hence the averaged cost is less than $0.482+0.001=0.483$. This proves the bound for every budget.
\end{namedproof}

\subsection{A simpler rule at larger sizes}\label{app:every}

\begin{namedproof}{Proposition~\ref{prop:finite}, the bound at $N\ge400$}
For $N\ge400$ choose $d=r$ with probability $7/8$ and $d=r/2$ otherwise, independently per pair with fair orientations. For $z=Z/\delta$ assign a score $S$ using $\sgn(0)=0$ here.
\[
 S=
 \begin{cases}
 (\log128)\sgn(z)\,\mathbf{1}\{|z|>1/6\} & d=r,\\
 (\log(15/4))\sgn(z)\,(2\mathbf{1}\{|z|>1\}-1) & d=r/2.
 \end{cases}
\]
The full-cap action can abstain. The half-cap action gets less weight and reverses small contrasts. Recommend A with probability $(1+\exp(-2\sum_i S_i))^{-1}$. The conditional error at sign $\eta$ is at most $\tfrac12\exp(-\eta\sum_i S_i)$ by the arithmetic--geometric mean inequality.

For a fixed discrepancy put $b=1-|u|/\delta$. The possible means of $\eta z$ are $b,2-b$ at full cap and $b-1/2,3/2-b$ at half cap. Suppose the observation is within strictly less than $1/6$ of its mean. If $b\le1/3$, the full-cap score is correct in the aligned orientation and either correct or zero in the other. Both half-cap scores are correct. If $b\ge1/3$, both full-cap scores are correct and $e^{-\eta S}\le15/4$ at half cap. Averaging the branch bounds and charging at most $128$ on the exceptional event gives
\[
 \E e^{-\eta S}\le
 \max\left\{\tfrac7{16}(1+\tfrac1{128})+\tfrac18\tfrac4{15},
              \tfrac7{8\cdot128}+\tfrac18\tfrac{15}4\right\}
 +256e^{-400/36}<0.48.
\]
Indeed the conditional noise tail is at most $2e^{-N/36}$ for each action. Independence at fixed centers now gives risk at most $\tfrac12(0.48)^B$ for every $B$, strictly below the prescribed lower bound. Only the two magnitude choices and independent coins are needed to schedule the experiment.
\end{namedproof}
\section{A finite two-gap obstruction}\label{app:gapexample}

\begin{namedproof}{the finite comparison in Section~\ref{sec:weighted}}
Use either $n=r=10^6$ or $n=r=4\cdot10^6$ and set $(\delta,D_\ell,D_h)=\sigma(28,25,30.5)$. Both gaps are at most $1/32$. Both sizes allow magnitudes $n$ and $16n/25$ with integral arm quotas. Since $2\delta-D_\ell-D_h=\sigma/2$, Lemma~\ref{lem:weighted} gives $R_\ell+56R_h\ge31/64$ for the same decision rule, including its choice of allocation, at the two gaps. At the high gap, full imbalance and the ordinary sign have margin at least $2.5\sigma$. Thus a high-gap risk of at most $e^{-25/4}$ is attainable, and every common rule meeting it has
\[
 R_\ell\ge31/64-56e^{-25/4}>0.3762 .
\]

At the low gap, choose the two magnitudes equally and take an independent fair orientation. Write $z=Z/\sigma$. At magnitude $n$ reverse the sign of $z$ for $0<|z|\le5$. At $16n/25$ reverse for $0<|z|\le14$. Use its ordinary sign outside those intervals and toss a fair coin at zero. These cutoffs are specific to the example. The signals in noise units are $25$ and $16$.

Suppose the perturbation of $\eta z$ from its conditional mean has magnitude \emph{strictly} below two. Both aligned orientations succeed, since their means are at least $25$ and $16$, respectively. In the adverse orientation put $k=28-|u|/\sigma$. The means and guaranteed regions are
\[
\begin{array}{ccl}
 d & \text{signed mean} & \text{guaranteed values of }k\\
 \hline
 n & k-3 & [0,1]\ \cup\ [10,28]\\
 16n/25 & k-12 & [0,10]\ \cup\ \{28\}.
\end{array}
\]
For example, at $k=10$ the two signed means are $7$ and $-2$. The strict bound gives an observation above $5$ or strictly between $-14$ and zero, respectively. Closing the noise interval permits a wrong reversal at $5$ and a tie at zero. The possible failure intervals $(1,10)$ and $(10,28)$ are disjoint. At any fixed discrepancy at most one of the four equiprobable choices can err on the strict event. Hoeffding bounds its complement by $2e^{-4}$ conditional on each choice. This gives $1/4+2e^{-4}<0.2867$, already strictly below the forced error.

To compare directly with the optimal exponents let $R_\ell^\star,R_h^\star$ denote the known-gap minimax risks. Charge the possibly bad choice one unit and the other three only their tails. At the high gap, use a fair orientation and the binomial swap calculation from Section~\ref{sec:finite}. The two signed mean differences are at least $2.5\sigma$ and $30.5\sigma$. Consequently
\[
 R_\ell^\star\le\tfrac14+\tfrac32 e^{-4}<0.2775,\qquad
 R_h^\star\le\tfrac14(e^{-25/4}+e^{-16})<0.000483,
\]
where the second exponential in the last bound was enlarged. A policy attaining at least $4/5$ of both exact exponents would satisfy
\[
 R_\ell\le(R_\ell^\star)^{4/5}<0.359,\qquad
 R_h\le(R_h^\star)^{4/5}<0.00223
\]
by taking fifth powers. Then $R_\ell+56R_h<0.48388<31/64$, a contradiction. Thus some gap loses more than a fifth of its exponent. The assertion about the low gap alone requires the high-gap target.
\end{namedproof}

\section{A narrow interval across cancellation}\label{app:window}

Write $T=\delta/\sigma$, $g=a-\delta$ and $\tau=\sigma\sqrt{\Lstar}$. For $\Mstar<1024$ the ordinary sign attains a universal constant fraction, so take $\Mstar\ge1024$. Assume the specified signal interval is nonempty. Design at $a_0=\delta-\tau>0$. Here $M_0=M(a_0)$, with the argument denoting signal, satisfies $M_0\asymp\Mstar$. Indeed $1+\sqrt{\Lstar}\le\Mstar\le2^{(\Mstar-1)/4}\le T^{1/4}$ and hence $\delta/(\sigma+\tau)\ge T^{3/4}$. Throughout $|g|\le\tau$ we have $v\le\Lstar$ and $q\le4$, so the minimum-gap guarantee at $a_0$ suffices.

For $B\ge2$ and $g\ge-\tau$, raise the first threshold in the two-group test to $2\tau$ and tune reversal to $a_0$. For $-\tau\le g<4\tau$ a wrong first decision requires noise at least $\tau$ in magnitude, and the second group gives exponent at least $(B-B_1)\log(M_0/40)/2$ by the minimum-gap guarantee. Here $F_B=O(B\Lstar)$ and $M_0\ge768$, so even for a single second-group pair the majority bound is below $1/4$. For $g\ge4\tau$ the first signed mean exceeds the threshold by at least $g/2$, so deferral or error costs at most $e^{-B_1 v/4}$. These bounds yield the constant fraction as in Section~\ref{sec:policy}.

\section{One-pair adaptation at or above cancellation}\label{app:one}
\begin{namedproof}{the one-pair refinement}
Write $T=\delta/\sigma$. For $\Lstar<16^4$ the sign test suffices up to a universal factor, and Theorem~\ref{thm:full} supplies the converse. Henceforth let $\Lstar\ge16^4$, so in particular $T\ge 2\Lstar$ and $2\sigma\sqrt{\Lstar}\le\delta/6$.
Recall $\tau=\sigma\sqrt{\Lstar}$, $g=a-\delta$ and $D_\ast=\delta n/r$ from Section~\ref{sec:unknown}. For the lower bound on one-pair efficiency, apply the reversal rule at $D_\ast$ to a shorter geometric sequence. Take targets
\[
 H_j=16^j\sigma\Lstar^{1/4}\le\sigma\sqrt{\Lstar},
 \qquad j=0,1,\ldots
\]
and round as before. There are $J_1=1+\lfloor\log_{16}(\Lstar)/4\rfloor\ge2$ choices. The nominal distances satisfy $h\le2\tau$ and $h\le\delta/6$. The probability of reversal-test error is at most $1/J_1+2e^{-\sqrt{\Lstar}/16}<0.51$ by Section~\ref{sec:scales} and the minimum-gap argument. The bound is $O(1/\log\Lstar)$, giving exponent at least a constant times $1+\log(1+\log\Lstar)$. This suffices for $g\le16\tau$, since $v\le256\Lstar$. For $g\ge16\tau$, even the adverse signed mean $g-h(1+g/\delta)$ exceeds $3h/2+g/4$. The error is then at most $e^{-v/16}$.

For any chosen magnitude put $h=\delta(1-d/r)$ at the boundary. For the converse let $t=\Lstar$ and $\pi_0=\Pr\{h\ge t\sigma\}$, common across gaps. A policy guessing without data may take $d=r$ and ignore the observations. If $\pi_0\ge1/2$, choose $D_1$ with signal $\delta+t\sigma$, feasible by the slack assumption. On this event $D_1d/n\le\delta$. The all-magnitude prior of Section~\ref{sec:strong} with $\lambda=\sigma$ gives conditional overlap at least $c/\Mstar$. In the endpoint case the residual is below $\sigma/2$ despite $v(D_1)=t^2$. Thus the exponent is at most $O(t)$ against order $t^2$.

If $\pi_0<1/2$, take $D_\ast$ and truncate the same prior. Keep both endpoint atoms and normalize the continuous half on $0\le\delta-|U|\le2t\sigma$, replacing $\log(1+\delta/\sigma)$ by $\log(1+2t)$. For $h<t\sigma$ the matched interval when $h\ge\sigma/2$ has both depths between $h/2$ and $3h/2$, so survives truncation. For smaller $h$ match the atoms. The overlap is at least $c/(1+\log t)$ on an event of probability at least half. The exponent at $D_\ast$ is consequently $O(1+\log(1+\log t))$ against order $t$. This proves the refinement.
\end{namedproof}

\section{Adapting to an unknown drift bound}\label{app:drift}
\begin{proof}
Write $T=a/\sigma$, $L_0=\mathcal L(a)$ and $\tau=\sigma\sqrt{L_0}$. The scale count $M$ is maximal at $\delta=a$, possibly tied. Indeed for $\delta>a$ the ratio $\delta/(\sigma+\delta-a)$ is bounded by $\max\{1,T\}$. The sign rule of Section~\ref{sec:upper} thus attains a fraction at least $c/L_0$ with no knowledge of $\delta$. For $L_0<16^4$ this also suffices up to constants on the restricted interval, and Theorem~\ref{thm:full} gives the reverse inequality on both intervals. Now assume $L_0\ge16^4$.

\paragraph{Bounds up to $a$.}
Let $g=a-\delta\ge0$. Since $q\le 2+2v$ and $v=ng^2$, the oracle exponent is at most $C B(v+L_0)$. Use the same two groups as in Section~\ref{sec:unknown} at nominal tolerance $a$ and known gap $D$. The full-cap signed means are at least $g$. The first group's concentration bounds at threshold $\tau$ are unchanged. The second group works for every drift up to $a$ by design and gives exponent at least $c B L_0$. This proves the constant fraction for $B\ge2$.

For one pair use the shorter scale window of Appendix~\ref{app:one} with $h=a(1-d/r)$. If $g\le16\tau$ the analysis at tolerance $a$ suffices. If $g\ge16\tau$, the adverse signed mean is at least $g-h>3h/2+g/4$, giving the same tail bound. Conversely, the law of $h$ is common to tolerances $a$ and $a-L_0\sigma$. If at least half the mass has $h\ge L_0\sigma$, at the smaller tolerance the action signal is at most the tolerance on this event. The common prior of Section~\ref{sec:strong} at this tolerance and $\lambda=\sigma$ gives exponent at most $O(L_0)$ against an oracle of order $L_0^2$. Otherwise the truncated prior at $\delta=a$ gives exponent $O(1+\log(1+\log L_0))$ against order $L_0$, just as in the gap comparison.

\paragraph{All tolerances.}
Let $t=\sqrt{a\sigma}$, $\delta_\ell=a+t$, $\delta_h=a-t/2$ and $w=t/2$. Both bounds are admissible and $3t/2\le a$ since $T\ge16$. Under the positive gap with the looser bound draw $U$ uniformly from the four strips
\[
 \pm[\delta_h-w,\delta_h],\qquad
 \pm[\delta_\ell-w,\delta_\ell].
\]
Under the negative gap with the tighter bound take $U'$ uniform on $[-\delta_h,\delta_h]$. As before, use independent draws across pairs and the symmetric centers of Section~\ref{sec:strong}. For $m=Dd/n$ match $U=-s(c-x)$ to $U'=U+2sm$ with $0\le x\le w$. Take $c=\delta_h$ when $2m\le a$ and $c=\delta_\ell$ otherwise. In the first case $-\delta_h\le sU'\le-\delta_h+w+a\le\delta_h$. In the second, $sU'$ lies between $-\delta_\ell+a$ and $-\delta_\ell+w+2a=\delta_h$. Thus both means match within the tighter support. Multiplying the tight density by $K=\delta_h/(2w)\ge1$ matches the loose density on a strip of mass $1/4$. Writing $R(\delta)$ for the risk of a given policy at tolerance $\delta$, the weighted product argument gives
\[
 R(\delta_\ell)+K^B R(\delta_h)\ge(31/128)^B .
\]
At $\delta_\ell$ the oracle exponent is of order $BL_0$ since $(a+t)/(\sigma+t)=\sqrt T$. At $\delta_h$ the margin term is $T/4$ and the exponent has order $BT$. Since $K=\sqrt T-1/2$, the same two cases as for Lemma~\ref{lem:weighted} bound efficiency above by $C/L_0$.

Finally the sign rule uses neither parameter and $\mathcal L(a)\le \mathcal L(\bd r/n)$. For the converse restrict to the single gap $D=\bd$. This proves the result with both parameters unknown.
\end{proof}

\section{Sensitivity to the drift assumption}\label{app:sensitivity}
\paragraph{Interpreting the discrepancy bound.}
In the comprehension example the two cohorts might be formed concurrently from the same traffic source, with common eligibility filters, time window and routing rules fixed before treatment. Historical comparisons on untouched cohorts can reveal obvious mismatches. They cannot certify a deterministic bound on future counterfactual centers. The matching accuracy needed for weak signals is interpretable in probability units. At $n=10{,}000$, $\sigma$ is one percentage point. A one-point bound doubles $1+n\delta^2$ relative to perfect matching, whereas a five-point bound makes it 26. These are factors in the rate expression, not exact sample-size ratios.

\paragraph{When drift is hard to bound.}
At fixed $r$ the ordinary fair-orientation sign test needs no drift input. For the realized sequence put $\overline{u^2}=B^{-1}\sum_i u_i^2$. Keeping $u_i^2$ in each exponential moment in Section~\ref{sec:upper} bounds its error by
\[
 \exp\{-Ba^2/(\sigma^2+2\overline{u^2})\}.
\]
This describes risk for fixed centers even if the analyst cannot measure their discrepancies. It also explains why the price of uncertainty concerns a possible improvement over this simple rule.

\paragraph{Local stability of the finite comparison.}
Fix $n,r$ and nominal parameters satisfying Proposition~\ref{prop:finite} with $N\ge8$. Keep the polynomial rule, including its normalization by the nominal $\delta$, unchanged. In a sufficiently small neighborhood of the nominal gap and discrepancy bound within the model, the comparison of $(0.483)^B/2$ with $(0.49894)^B/2$ persists for every $B\ge1$. To see this, let the true parameters be $D,\delta'$. The one-pair expected cost of the true sign is continuous in $D$ and the centers because the outcome space is finite. Its uniform bound strictly below $0.483$ persists locally. Otherwise a sequence of violations approaching the nominal parameters would have a subsequence with fixed sign and convergent centers, giving a violation at admissible nominal centers. The product constraint holds for every observation.

For the converse use prior discrepancies $\pm\min\{Dd/n,\delta'\}$ at each prescribed magnitude $d$. The two mixture laws and their overlap are continuous in $D,\delta'$. At the nominal parameters the overlap strictly exceeds $0.49894$ for each of finitely many actions, so one neighborhood works for all of them. Both bounds now multiply as before. This argument gives no numerical tolerance or guarantee for an arbitrary gap above a known minimum.

\paragraph{Sensitivity of the reversal test.}
Use all $J$ targets of Section~\ref{sec:scales} uniformly at nominal tolerance $\delta$. Let $h_{\min}$ and $h_{\max}$ be their smallest and largest distances after rounding. For a true gap at least the design gap, the one-pair error bound $10/M$ for $M\ge64$ remains valid whenever $|u|\le\delta+h_{\min}/4$. Indeed with the notation of Section~\ref{sec:unknown}, for $k'\le h/2$ the adverse signed mean is now in $[-h-h_{\min}/4,-h/2]$. A perturbation of at most $h/4$ leaves the contrast in the reversal interval, including the outer endpoint. The other cases are unchanged. This tolerance is one-sided and local. For example, at a true gap equal to the design gap and $|u|=\delta+2h_{\max}$, every adverse mean is $-h-2h_{\max}$. All scales then make an error on the small-noise event in that orientation, provided these centers are admissible.

If at most $j<B/2$ pairs violate the enlarged bound, at least $B/2-j$ errors among the remaining pairs are necessary for an incorrect majority. With independent targets across pairs and $M\ge64$, the probability is at most
\[
 2^B (10/M)^{B/2-j}.
\]
The bound permits arbitrary discrepancies within the model's center range on those $j$ predetermined pairs. It still requires the slot sequence to be fixed before randomization.

\section{Adaptive sizes under a pair budget}\label{app:sizes}

The cost unit matters. Suppose at most $B$ pairs are allowed, each pair still uses two slots of the same size, and there is no separate participant budget. Sizes and allocations may depend on all past observations and private coins. The fixed sequence of centers continues to be indexed by slot. The next two results concern the experiment at a known gap.

\paragraph{Common fractional cap.}
Fix a feasible reference size and magnitude $(n_0,r_0)$ with $r_0>0$. Allow $n_i\le n_0$ and $d_i/n_i\le r_0/n_0$. Then the capped conclusions of Theorem~\ref{thm:full} hold at $(n_0,r_0)$. With equality required in the fraction, the prescribed conclusions hold there.

\begin{proof}
Use the reference action for achievability, allowing all feasible reference-size magnitudes in the capped case. Evaluate $a,q,v,\lambda,M,\sigma$ at the reference design. Every allowed action has $m=\Delta d_i/n_i\le a$ and $q_i=m^2/(1/n_i+\delta^2)\le q$. For $q\le1/512$ apply the last bound of Lemma~\ref{lem:weak} and Section~\ref{sec:paths}. Otherwise use the same priors as in Section~\ref{sec:strong}. With a fixed fraction the mean residual is $(a-\delta)_+$, giving $n_i z^2\le v$. Under a cap the continuous matching interval for $h=\delta-m\ge\lambda/2$ is unchanged. The endpoint case has $n_i z^2\le n_0 z^2\le1+v$, including $\delta=0$. Thus the very same pair overlaps and path argument apply. They also give the one-pair assertions without a restriction on $q$.
\end{proof}

\paragraph{Common absolute cap.}
Allow $d_i\le\min(n_i,r)$ for an integer $r\ge1$, with size $r$ available. Sizes may exceed $r$. The capped conclusions of Theorem~\ref{thm:full} now hold at $(r,r)$.

\begin{proof}
Take size $r$ throughout for the upper bounds. Evaluate the parameters at $(r,r)$, so $a=\Delta$ and $\sigma=r^{-1/2}$. Every action satisfies $m\le\Delta$ and $n_i m^2=\Delta^2d_i^2/n_i\le r\Delta^2$. Hence $q_i\le q$ by comparing both terms of $1/q_i$ for $m>0$. This suffices for the small-$q$ argument.

For the general overlap use the capped prior at $(r,r)$. At $\delta=0$ the center difference is zero and $n_i m^2\le v$. For $\delta>0$ and $h=\delta-m\ge\lambda/2$, use the same continuous matching as before. If $h<\lambda/2$ but $h\ge\delta/2$, still use $|x|\le h/2$ in that matching. The common mass is at least
\[
 \frac{h}{4(\lambda+3h/2)\log(1+\delta/\lambda)}
 \ge\frac1{14},
\]
since $\log(1+\delta/\lambda)\le\delta/\lambda$ and $3h/2<3\lambda/4$. This extra case avoids charging a very large slot for a small signal.

In the remaining case $h<\min(\lambda/2,\delta/2)$ we have $m>\delta/2$. Match the opposing endpoint atoms. If $\Delta\le2\delta$, then $n_i\le r\Delta/m\le4r$, giving $n_i h^2\le4(1+v)$ by the endpoint argument at size $r$. If $\Delta>2\delta$, then $|h|\le m$ and $n_i h^2\le r\Delta^2\le4v$. Thus each pair has overlap at least $c\,e^{-128v}/M$ for a universal $c>0$. Composition gives the claimed orders, including the one-pair comparison with the reference prescribed design. No assertion here requires a learner using a \emph{fixed absolute} magnitude and variable sizes to have a fixed signal.
\end{proof}

For example, take even $r$, maximum size $2r$, fixed $\Delta>0$ in the model and $\delta=\Delta/2$. At size $2r$ the absolute cap is exactly at cancellation, so one-pair capped risk has asymptotic order $1/\log r$. Size $r$ permits full imbalance and risk at most $e^{-r\Delta^2/4}$. Plugging in the maximum size would therefore give the wrong order. A budget on total participants poses a different optimization problem.

\section{When every baseline is close to a boundary}\label{app:rare}

If all valid Bernoulli centers are allowed, the central lower-bound instances remain available and the tests in Theorems~\ref{thm:weak} and~\ref{thm:full} use only independence and boundedness. Those orders persist. Restricting \emph{all} centers to rare outcomes requires a new converse.

\paragraph{Proportional interval.}
Let $0<\varepsilon\le1$ be known. Suppose $\mu\in[\varepsilon/4,3\varepsilon/4]$ in every slot, $0<\Delta\le\varepsilon/32$ and $0\le\delta\le\varepsilon/2$. The reflected interval follows by complementing the observations and reversing the sign. On these classes $\mu(1-\mu)\asymp\varepsilon$ uniformly. Use
\[
 \sigma^2=\varepsilon/n,\qquad q_i=\frac{\Delta^2d_i^2}{n_i\varepsilon+n_i^2\delta^2},
 \qquad v=\frac{(a-\delta)_+^2}{\sigma^2},
\]
and form $q,\lambda,M$ with the new $\sigma$. Under $\Delta d_i\le\sqrt{n_i\varepsilon}/16$ and $\sum_i q_i\le Q$ pathwise, every policy has risk at least $\tfrac14e^{-240 Q}$. Prescribed sizes and magnitudes admit risk at most $\min\{1/2,\exp(-\sum_i q_i/6)\}$. With fixed size, the orders in Theorem~\ref{thm:full} hold throughout this proportional class. These claims concern a common scale for the entire class. They do not justify plugging an unknown local variance into a bound for arbitrary centers.

\begin{proof}
We first control the change in a pooled law when all probabilities move together, then measure the cost of moving only the $d$ changing positions. Write $\|g\|_F^2=\sum_x g(x)^2/F(x)$ for a signed vector $g$ supported on a probability law $F$. For any joint mixing of $(g,F)$, Cauchy--Schwarz gives $\|\E g\|_{\E F}^2\le\E\|g\|_F^2$.

\paragraph{A second-difference bound.}
For the count law $F$ of $n\ge2$ independent bits with probabilities in $[\varepsilon/8,7\varepsilon/8]$ and distinct indices $i,j$, we claim
\begin{equation}\label{eq:rare-score}
 \|\nabla^2 F_{-i,-j}\|_F
 \le\frac{64\sqrt2}{\varepsilon\sqrt{n(n-1)}} .
\end{equation}
Use the differences of Appendix~\ref{app:bin}. Every bit law dominates $\kappa\Ber(p_0)$ as a measure for $\kappa=1/4$ and $p_0=\varepsilon/2$. Split off this component independently in the other $n-2$ bits and condition on their selectors and residual outcomes. If $k$ reference bits remain, the numerator is a shifted $\nabla^2\Bin(k,p_0)$ and the denominator dominates $\kappa^2\Bin(k+2,p_0)$ with the same shift.

Relative to $\Bin(k+2,p_0)$, the signed density of $\nabla^2\Bin(k,p_0)$ is the average over unordered pairs of the products of scores $(X_i-p_0)/[p_0(1-p_0)]$ for $k+2$ independent reference bits. Indeed weighting one bit by this score replaces its law by the mass at one minus the mass at zero. Averaging over pairs is a symmetric function of the bits, hence a function of their sum. Distinct products are orthogonal, since some centered factor appears just once. Thus the squared norm is exactly
\[
 \frac{2}{(k+1)(k+2)p_0^2(1-p_0)^2}.
\]
For $K_2\sim\Bin(n-2,\kappa)$, the integral in Lemma~\ref{lem:weak} gives $\E[1/((K_2+1)(K_2+2))]\le1/[\kappa^2 n(n-1)]$. Mix back, including the denominator factor $\kappa^{-2}$, and use $p_0(1-p_0)\ge\varepsilon/4$ to obtain~\eqref{eq:rare-score}.

\paragraph{Smoothing the center.}
In each slot draw $\mu=\varepsilon/2+\delta(X-1/2)$ independently with $X\sim\mathrm{Beta}(3,3)$. Align $n-d$ common probabilities as in Lemma~\ref{lem:weak}. For $d>0$ interpolate the other $d$ probabilities as $\mu+t$ for $|t|\le\Delta/2$. Let $F=F(\mu,t)$ be the conditional count law, $p_i$ its bit parameters, and $j$ a changing position. Differentiating the convolution and subtracting the common derivative gives
\[
 \partial_t F=d\nabla F_{-j},\qquad
 n\nabla F_{-j}=\partial_\mu F+
 \sum_{i\ne j}(p_i-p_j)\nabla^2F_{-i,-j}.
\]
Here $F_{-j}-F_{-i}=(p_i-p_j)\nabla F_{-i,-j}$. The remainder has norm at most $2\sqrt2$ by~\eqref{eq:rare-score} and $\Delta\le\varepsilon/32$. It is empty at $n=1$.

Write $\bar F=\E_X F$. The norm of $\E_X\partial_\mu F$ relative to $\bar F$ is at most $8\sqrt{n/\varepsilon}$, since the full bit score has variance $\sum_i1/[p_i(1-p_i)]\le64n/\varepsilon$ and conditioning on the count cannot increase it. For $\delta>0$ the same norm is at most $\sqrt{40}/\delta$. Indeed, writing $f(x)=30x^2(1-x)^2$ for the beta density, integration by parts gives
\[
 \E_X\partial_\mu F=-\delta^{-1}\E_X[F f'(X)/f(X)],\qquad
 \int_0^1 f'(x)^2/f(x)\,dx=40 ,
\]
and the boundary term vanishes. Apply the mixing inequality. Consequently
\[
 \|\partial_t\bar F\|_{\bar F}
 \le \frac dn\left(\min\{8\sqrt{n/\varepsilon},\sqrt{40}/\delta\}+2\sqrt2\right),
\]
omitting the drift term at zero. Integrating the square-root speed along the interval of length $\Delta$, the affinity loss is at most $\Delta^2/8$ times the squared upper bound. Using $\delta\le1/2$ and $\Xi=\Delta^2d^2$ yields
\[
 1-\rho\le\min\{15\Xi/(n\varepsilon),8\Xi/(n^2\delta^2)\}\le30q_i.
\]
The loss vanishes at $d=0$. Its first bound is at most $15/256$ under the weak-signal restriction. Section~\ref{sec:paths} gives the pathwise risk bound, with slot affinity at least $e^{-60q_i}$. The same conclusion holds when each $q_i\le1/60$.

\paragraph{Tests and large signals.}
The conditional contrast has variance at most $2\varepsilon/n$. Bernstein's exponential-moment inequality for centered terms bounded by $1/n$ gives a variance proxy of at most $2\varepsilon/[n(1-|t|/(3n))]$ at $|t|<3n$. Averaging a fair orientation adds $\delta^2$ as in Section~\ref{sec:upper}. Use weights $t_i=m_i/(3\varepsilon/n_i+\delta^2)\le n_i/96$. Evaluating the exponential moment at these weights gives exponent at least $\sum_i m_i t_i/2\ge\sum_i q_i/6$. The coupling and fair-tie proof is unchanged. Conditional deviations of size $0<x\le\varepsilon$ have two-sided probability at most
\[
 2\exp\{-n x^2/(4\varepsilon+2x/3)\}\le2e^{-nx^2/(5\varepsilon)}.
\]
The one-sided version on the average of $B$ pairs gives margin exponent at least $Bv/5$. For reversal the grid still has step at most $\sigma/16$. Use $x=h/4$, giving tail at most $2e^{-\delta/(80\lambda)}$. For $M\ge64$ this is at most $160/2^{M-1}\le1/M$. The argument for smaller $M$ is identical.

For the remaining converse use centers $\varepsilon/2\pm U/2$ in Section~\ref{sec:strong}. Translating the bit probabilities to match the opposite slot means keeps them in $[13\varepsilon/64,51\varepsilon/64]$. In the derivative proof of Appendix~\ref{app:bin}, the first norm of each second difference is at most the right side of~\eqref{eq:rare-score} by Cauchy--Schwarz. Integrating gives TV at most $16\sqrt2\Delta^2/\varepsilon$ per slot, including zero cost at size one. Four replacements cost at most $\sqrt2/16<1/8$. The translation likelihood ratio has second moment at most $\exp(128nz^2/\varepsilon)$ since $p_i(1-p_i)\ge\varepsilon/64$. Lemma~\ref{lem:overlap} therefore holds with $32nz^2$ replaced by $128z^2/\sigma^2$. The matched mass argument depends only on $\delta/\lambda$ and the endpoint inequality $z^2/\sigma^2\le1+v$. Composition, using the smooth prior when $q\le1/60$, proves the asserted orders.
\end{proof}
\label{proofend}
\end{document}